\documentclass{article}%
\usepackage{graphicx}
\usepackage{amsmath,amssymb,amsfonts}%
\usepackage{theorem}%
\usepackage{color}%
\usepackage{hyperref}
\usepackage[font={small, it}]{caption}
\usepackage{caption}
\usepackage{subcaption}

\usepackage{placeins}

\usepackage{float}
\usepackage{tikz-cd}
\tikzcdset{scale cd/.style={every label/.append style={scale=#1},
    cells={nodes={scale=#1}}}}
\usepackage{forest}
\usepackage{tikz-qtree}
\usetikzlibrary{trees}    
\theoremstyle{change}%
\usepackage{cite}

\newtheorem{theorem}{Theorem}

\newtheorem{definition}[theorem]{Definition}

\newtheorem{lemma}[theorem]{Lemma}

\newtheorem{proposition}[theorem]{Proposition}
\newtheorem{remark}[theorem]{Remark}

\newenvironment{proof}[1][Proof]{\noindent\textbf{#1.} }{\ \rule{0.5em}{0.5em}}

\newcommand{\se}{\mathfrak{se}(3)}

\newcommand{\R}{\mathbb{R}}

\begin{document}
\title{Classification and Controllability of Linear Control Systems on the Special Euclidean Group $SE(3)$}
\author{Adriano Da Silva \\
Departamento de Matemática\\
Universidad de Tarapac\'{a}, Arica, Chile \and
Okan Duman\\
Department of Mathematics \\
Yildiz Technical University - Istanbul, Turkey.\\
}
\date{\today }
\maketitle

\begin{abstract}

This paper establishes a complete classification of linear control systems (abbrev. as LCSs) on the special Euclidean group $SE(3)$ and provides a detailed controllability analysis of their generic classes. Using the Jordan decomposition of the associated derivations, we categorize the drift vector fields into semi-simple with a nontrivial hyperbolic part, strictly elliptic, and nilpotent, thereby classifying all possible LCSs on $SE(3)$. We show that when a system possesses a nontrivial hyperbolic drift, its dynamics are inherently restricted, and the system admits a unique, bounded control set with a nonempty interior. Conversely, for LCSs equipped with strictly elliptic drift, the dynamical behavior changes fundamentally. To analyze this setting, we utilize a geometric projection onto the tangent bundle of the $2$-sphere $TS^2$, regarded as a homogeneous space of $SE(3)$. Supported by detailed constructive proofs and illustrative geometric trajectory concatenations connecting the fixed points of the drift to the reachable sets, we demonstrate that the Lie algebra rank condition is sufficient to guarantee global controllability for this class of systems.
\end{abstract}

	

\section{Introduction}
Let $M$ be a finite dimensional $C^\infty$ manifold. Let us consider a control-affine system on the state space $M$ governed by the following family of ODEs:
\begin{equation*}\tag{$\Sigma_{M}$}
 \dot{p}(t) = \underbrace{\upsilon_{0}(p(t)) + \sum_{i=1}^{m} u_{i}(t)\upsilon_{i}(p(t))}_{:=F(p(t), u(t))}, \quad p \in M,
\end{equation*}
where $F: M \times \mathbb{R}^m \rightarrow TM$ is a smooth map characterizing the system dynamics, and the tuple $\boldsymbol{\upsilon} = (\upsilon_{0}, \upsilon_{1}, \ldots, \upsilon_{m})$ consists of smooth vector fields on $M$. The control input $u = (u_1, \ldots, u_m)$ is chosen from the admissible control class $\mathcal{U} \subset L_{\text{loc}}^{\infty}(\mathbb{R}, \mathbb{R}^m)$, which is composed of piecewise constant functions taking values in a compact, convex subset $U \subset \mathbb{R}^m$ such that $0 \in \text{int}(U)$.

A central question concerning $\Sigma_M$ is its controllability property, namely, whether the system can be steered between any two given states in positive time. When global controllability across the entire manifold is not attained, the mathematical analysis shifts to characterizing control sets, which are defined as the maximal invariant subregions of $M$ where exact controllability holds.

If the manifold $M$ is endowed with the structure of a Lie group, the control-affine system evolves considerably to become a much richer and more applicable class known as linear control systems. In this setting, the drift vector field $\upsilon_0$ is linear, meaning its flow is a one-parameter group of automorphisms, and the control vectors $\upsilon_i$ are invariant elements of the Lie algebra. The profound geometric and dynamical significance of this class is highlighted by Jouan’s Equivalence Theorem (see \cite[Theorem 6.1]{Jouan}). This result demonstrates that any control-affine system on a connected manifold, provided its associated vector fields are complete and generate a finite-dimensional Lie algebra, is diffeomorphically equivalent to an linear control system on a homogeneous space. This equivalence broadens the scope of the study of linear control systems, transforming it from a specialised topic into a powerful tool in the field of dynamical systems.

Due to the immense complexity of establishing comprehensive global controllability results for linear control systems on arbitrary Lie groups or their homogeneous spaces, various authors have instead focused their efforts on specific Lie algebraic structures, such as nilpotent \cite{ADS1}, solvable \cite{VA2}, semi-simple \cite{VAP}, and other distinct Lie groups \cite{A1, A2, VAM, VA1}. Analyzing linear control systems even within these classes, restricted to a maximum of two or three dimensions, is already highly challenging and analytically rich. As previous studies have demonstrated, the topological and geometric properties of a control set on the main group can be completely different from those on its homogeneous spaces; for instance, see \cite{VAM, VA1}. Extending this geometric analysis beyond low-dimensional settings leads to richer underlying algebraic and geometric structures and entails a substantial leap in analytical complexity. This complexity is also motivated by physical necessity, as many dynamical systems inherently couple translational and rotational motion. In rigid-body applications, classical local coordinates may introduce singularities and limit the description of complex maneuvers \cite{1111,2222,3333}. These limitations motivate the use of geometric control on the special Euclidean group $SE(3)$ \cite{4444,5555,6666}, which provides a global, singularity-free representation of position and orientation through the semi-direct product structure $SE(3)=SO(3)\ltimes\mathbb{R}^3$.

The classification of all possible linear control systems on $SE(3)$ provides a natural way to describe rigid-body dynamics: the linear drift captures the system's unforced motion, while the invariant vector fields represent the available physical actuation. Despite its theoretical and practical significance, however, a complete characterization of the controllability properties and control sets of these systems remains a challenging open problem, as the higher-dimensional setting, together with the semi-direct product structure of $SE(3)$, substantially increases the complexity of the analysis. Understanding the geometric and topological structure of these control sets requires a detailed analysis of their projections onto suitable homogeneous spaces.

In this paper, we establish a complete classification of LCSs on the special Euclidean group $SE(3)$ and carry out a detailed geometric analysis of their controllability properties. First, we lay the essential algebraic foundation by explicitly characterizing the Lie algebra derivations of $\mathfrak{se}(3)$ along with the automorphism groups of both $\mathfrak{se}(3)$ and $SE(3)$. By characterizing the linear vector fields via the Jordan decomposition of their associated derivations, we categorize all LCSs on $SE(3)$ into three distinct, mutually exclusive classes: semi-simple with a nontrivial hyperbolic part, strictly elliptic, and nilpotent. Significantly, since semi-simple derivations with distinct eigenvalues form an open and dense subset in the Lie algebra, these classes capture the generic dynamical behavior of LCSs on $SE(3)$. 

For systems governed by a nontrivial hyperbolic drift, a canonical projection onto $\mathbb{R}^3$ demonstrates that the global dynamics are fundamentally dictated by this Euclidean component; under the Lie algebra rank condition (abbrev. as LARC), we prove the existence of a unique, bounded control set with a nonempty interior whose invariance is determined by the hyperbolic eigenvalue. Finally, we analyze the controllability of systems with trivial hyperbolic parts, namely elliptic drifts. A key aspect of our approach involves geometrically inducing these systems onto the tangent bundle of  $2$-sphere $TS^2$, regarded as a homogeneous space of $SE(3)$. By projecting onto $TS^2$, we reduce the complexity of the systems under study and explicitly associate controllability with the topological and geometric relations between the fixed points of the drift and the reachable sets. In conclusion, we precisely demonstrate that any LCS that satisfies LARC on $SE(3)$ with an elliptic drift is controllable.


\section{Preliminaries}\label{preli}
This section establishes the foundational concepts and mathematical basis regarding dynamical systems required for the subsequent analysis.

\subsection{Concepts of controllability and control sets}
For a given initial state $p \in M$ and an admissible control $u \in \mathcal{U}$, the corresponding trajectory of the system $\Sigma_{M}$ is the unique absolutely continuous curve $\tau \mapsto \phi(\tau, p, u)$ on $M$ that satisfies the initial condition $\phi(0, p, u) = p$.  Without loss of generality, we assume that every trajectory of the system $\Sigma_M$ is complete and can be uniquely extended to the entire real line. Consequently, the map
\begin{equation*}
    \phi: \mathbb{R} \times M \times \mathcal{U} \longrightarrow M, \quad (\tau, p, u) \longmapsto \phi(\tau, p, u),
\end{equation*}
satisfies the cocycle identity
\begin{equation*}
    \phi(\tau + s, p, u) = \phi\bigl(\tau, \phi(s, p, u), \Theta_s u\bigr)
\end{equation*}
for all $\tau, s \in \mathbb{R}$, $p \in M$, and $u \in \mathcal{U}$. Here, for each $s \in \mathbb{R}$, the map $\Theta_s: \mathcal{U} \to \mathcal{U}$ denotes the shift flow on the control space, defined by
\begin{equation*}
    (\Theta_s u)(t) := u(t + s), \quad \forall t \in \mathbb{R}.
\end{equation*}
For notational brevity, we frequently denote $\phi(\tau, p, u)$ by $\phi_{\tau, u}(p)$. The smoothness of the underlying vector fields implies that, for any fixed $\tau \in \mathbb{R}$ and $u \in \mathcal{U}$, the map $\phi_{\tau, u}: M \to M$ is a smooth diffeomorphism. Moreover, the cocycle property directly yields the following basic properties:
\begin{itemize}
    \item[(i)] The inverse of the diffeomorphism $\phi_{\tau, u}$ exists and is explicitly given by
    \begin{equation*}
        (\phi_{\tau, u})^{-1} = \phi_{-\tau, \, \Theta_\tau u}.
    \end{equation*}
    \item[(ii)] Since the state $\varphi_{\tau, u}(p)$ depends solely on the restriction $u|_{[0, \tau]}$ for any $\tau > 0$, the flow satisfies the concatenation rule as follow
    \begin{equation*}
        \phi_{\tau_2, u_2}\bigl(\phi_{\tau_1, u_1}(p)\bigr) = \phi_{\tau_1 + \tau_2, \, u}(p),
    \end{equation*}
    where the concatenated control $u \in \mathcal{U}$ is defined by
    \begin{equation*}
        u(t) := 
        \begin{cases}
            u_1(t), & \text{for } t \in [0, \tau_1], \\[1ex]
            u_2(t - \tau_1), & \text{for } t \in (\tau_1, \tau_1 + \tau_2].
        \end{cases}
    \end{equation*}
\end{itemize}

The set of points reachable from $p \in M$ and the set of points controllable to $p$ in exact time $\tau > 0$ are defined, respectively, as
\begin{align*}
    \mathcal{O}_\tau^{+}(p) &:= \{q \in M \mid \text{there exists } u \in \mathcal{U} \text{ such that } q = \phi(\tau, p, u)\}, \\
    \mathcal{O}_\tau^{-}(p) &:= \{q \in M \mid \text{there exists } u \in \mathcal{U} \text{ such that } p = \phi(\tau, q, u)\}.
\end{align*}
The positive and negative orbits of $p$ are then given, respectively, by
\begin{equation*}
    \mathcal{O}^{+}(p) := \bigcup_{\tau > 0} \mathcal{O}_\tau^{+}(p) \quad \text{and} \quad \mathcal{O}^{-}(p) := \bigcup_{\tau > 0} \mathcal{O}_\tau^{-}(p) .
\end{equation*}
\begin{definition}
A control-affine system $\Sigma_{M}$ is said to satisfy the LARC if the Lie algebra $\mathcal{L}$ generated by the family of vector fields $p \mapsto F_{u}(p) := F(p, u)$, for all controls $u \in U$, satisfies $\mathcal{L}(p) = T_{p}M$ for every $p \in M$. Furthermore, the system $\Sigma_{M}$ is controllable if $\mathcal{O}^{+}(p) = M$ for all $p \in M$.
\end{definition}

In particular, if the LARC is satisfied, the sets
\begin{equation*}
    \mathcal{O}_{\leq \tau}^{+}(p) := \bigcup_{0 < s \leq \tau} \mathcal{O}_s^{+}(p) \quad \text{and} \quad \mathcal{O}_{\leq \tau}^{-}(p) := \bigcup_{0 < s \leq \tau} \mathcal{O}_s^{-}(p), \quad \tau > 0,
\end{equation*}
have non-empty interiors for every $p \in M$.
 
Since achieving controllability across the entire manifold is generally demanding and often fails in complex geometries, it is crucial to identify the maximal regions where it does hold. In geometric control theory, these invariant subregions are known as control sets, which we formally define below.

\begin{definition}\label{def:controlset}
A non-empty subset $\mathcal{C} \subset M$ is called a control set for the system $\Sigma_{M}$ if it is maximal (w.r.t. set inclusion) among all subsets satisfying the following two conditions:
\begin{itemize}
    \item[(i)] For every $p \in \mathcal{C}$, there exists an control $u \in \mathcal{U}$ such that the forward trajectory remains entirely within $\mathcal{C}$, i.e., $\phi(\mathbb{R}^{+}, p, u) \subset \mathcal{C}$.
    \item[(ii)] For all $p \in \mathcal{C}$, the set $\mathcal{C}$ is contained within the closure of the positive orbit originating from $p$, i.e., $\mathcal{C} \subset \overline{\mathcal{O}^{+}(p)}$.
\end{itemize}
\end{definition}
As demonstrated in \cite[Proposition 3.2.4]{FW}, any subset $\mathcal{C} \subset M$ with a non-empty interior that satisfies the maximality criterion of condition (ii) is inherently a control set. It is critical to characterize these regions, as they reflect fundamental dynamical properties of the system, including equilibrium, recurrence points, and periodic or bounded trajectories. Furthermore, in \cite[Theorem 3.1.5]{FW}, exact controllability is guaranteed within the interior of the control set whenever the LARC is fulfilled.

To effectively analyze the dynamical properties of a system, such as the aforementioned control sets, it is often advantageous to transform the dynamics into a more tractable state space via coordinate changes or projections. This naturally leads to the concept of conjugated systems. Let $\Sigma_{M_1}$ and $\Sigma_{M_2}$ be two control-affine systems defined on finite-dimensional smooth manifolds $M_1$ and $M_2$, characterized by the vector fields $\boldsymbol{\upsilon} = (\upsilon_0, \upsilon_1, \dots, \upsilon_m)$ and $\boldsymbol{\eta} = (\eta_0, \eta_1, \dots, \eta_m)$, respectively.

\begin{definition}\label{def:conjugation}
Consider a smooth mapping $\mu: M_1 \rightarrow M_2$. A vector field $X$ on $M_1$ is said to be $\mu$-conjugated to a vector field $Y$ on $M_2$ if the pushforward of $X$ by $\mu$ coincides with $Y$. Pointwise, this means $d\mu_p(X(p)) = Y(\mu(p))$ for all $p \in M_1$. By extension, the control-affine systems $\Sigma_{M_1}$ and $\Sigma_{M_2}$ are called $\mu$-conjugated if this geometric relation holds for all corresponding pairs of their generating vector fields; that is, $d\mu \circ \upsilon_i = \eta_i \circ \mu$ for every $i \in \{0, 1, \dots, m\}$. Furthermore, if $\mu$ is a global diffeomorphism, the systems $\Sigma_{M_1}$ and $\Sigma_{M_2}$ are deemed equivalent.
\end{definition}

It is a fundamental observation that when two systems are equivalent, essential dynamical and topological features such as controllability, the structure of positive and negative orbits, and the precise geometry of control sets, are perfectly preserved. However, even in the broader case where $\mu$ is merely a smooth conjugation, one can still establish a profound spatial correspondence between the control sets of the respective state spaces. The following proposition outlines this geometric relationship, see \cite[Proposition 2.4]{ADS1}.

\begin{proposition}\label{prop:conjugation_control_sets}
Let $\Sigma_{M_1}$ and $\Sigma_{M_2}$ be two $\mu$-conjugated control-affine systems that both satisfy the LARC. Then the following assertions hold
\begin{enumerate}
    \item[(i)] If $\mathcal{C}_{M_1}$ is a control set for the system $\Sigma_{M_1}$, then there exists a control set $\mathcal{C}_{M_2}$ for $\Sigma_{M_2}$ such that the image of $\mathcal{C}_{M_1}$ is contained within it, i.e., $\mu(\mathcal{C}_{M_1}) \subset \mathcal{C}_{M_2}$.
    \item[(ii)] Suppose there exists a point $q \in \mathrm{int}(\mathcal{C}_{M_2})$ such that  $\mu^{-1}(q) \subset \mathrm{int}(\mathcal{C}_{M_1})$. Under this assumption, the preimage of the entire control set $\mathcal{C}_{M_2}$ exactly recovers $\mathcal{C}_{M_1}$, yielding $\mathcal{C}_{M_1} = \mu^{-1}(\mathcal{C}_{M_2})$.
\end{enumerate}
\end{proposition}

\subsection{Linear control systems on Lie groups}
\begin{definition}
Consider a connected Lie group $G$ with Lie algebra $\mathfrak{g}$. A vector field $\mathcal{X}$ on $G$ is called linear when its flow $\left\{\varphi_t\right\}_{t \in \mathbb{R}}$ acts as a one-parameter subgroup of $\mathrm{Aut}(G)$. Such $\mathcal{X}$ uniquely defines a derivation $\mathcal{D}$ of $\mathfrak{g}$ through its differential at the identity $e$
\begin{equation*}
    (d\varphi_t)_e = \mathrm{e}^{t\mathcal{D}}, \quad \text{for all } t \in \mathbb{R}.
\end{equation*}
Consequently, the flow satisfies the following identity via the exponential map
\begin{equation*}
    \varphi_t(\exp Y) = \exp\left(\mathrm{e}^{t\mathcal{D}}Y\right), \quad \text{for all } t \in \mathbb{R} \text{ and } Y \in \mathfrak{g}.
\end{equation*}    
\end{definition}
A linear control system on $G$ is governed by the following family of differential equations:
\begin{equation}\tag{$\Sigma_G$}
    \dot{p}(s) = \mathcal{X}(p(s)) + \sum_{i=1}^m u_i(s) Y^i(p(s)).
\end{equation}
Here, the drift $\mathcal{X}$ is a linear vector field, each $Y^i$ is a left(or right)-invariant vector field, and $u = (u_1, \ldots, u_m) \in \mathcal{U}$ denotes the admissible control input. The solutions of such linear systems are intrinsically related to the flow of the drift $\mathcal{X}$. Specifically, the trajectory starting at any initial state $p \in G$ can be expressed via left translation as
\begin{equation*}
    \phi(t, p, u) = \phi(t, e, u) \varphi_t(p) = L_{\phi(t, e, u)}\bigl(\varphi_t(p)\bigr).
\end{equation*}

As a consequence of the previous formula, we obtain the following properties of the reachable sets originating from the identity element (see, e.g., \cite[Proposition 2]{Jouan2}).

\begin{proposition}\label{reachsetid}
For an linear control system on a Lie group, the following assertions hold
\begin{itemize}
    \item[(i)] $\mathcal{O}_{\tau_1 + \tau_2}^{+}(e) = \varphi_{\tau_2}\left(\mathcal{O}_{\tau_1}^{+}(e)\right) \mathcal{O}_{\tau_2}^{+}(e)$ for all $\tau_1, \tau_2 > 0$,
    \item[(ii)] $\mathcal{O}_{\tau_1}^{+}(e) \subset \mathcal{O}_{\tau_2}^{+}(e)$ for all $0 < \tau_1 < \tau_2$,
    \item[(iii)] $\mathcal{O}_{\leq \tau}^{+}(e) = \mathcal{O}_{\tau}^{+}(e)$ for all $\tau > 0$.
\end{itemize}
\end{proposition}


\begin{remark}
As detailed in \cite{AyalaDaSilvaJouan}, the classical Jordan decomposition extends to linear vector fields. Let $\mathcal{X}$ be a linear vector field on a connected Lie group $G$ with associated derivation $\mathcal{D}$. We say $\mathcal{X}$ is \textit{semi-simple}, \textit{elliptic}, \textit{hyperbolic}, or \textit{nilpotent} if its associated derivation $\mathcal{D}$ possesses the respective algebraic property. 

By the uniqueness of the Jordan decomposition of $\mathcal{D}$ and the connectedness of $G$, the unique Jordan decomposition of $\mathcal{X}$ is given by
\begin{equation*}
    \mathcal{X} ={\mathcal{X}_{\mathcal{E}} + \mathcal{X}_{\mathcal{H}}}
     + \mathcal{X}_{\mathcal{N}}.
\end{equation*}
Here, $\mathcal{X}_{\mathcal{S}} = \mathcal{X}_{\mathcal{E}} + \mathcal{X}_{\mathcal{H}}$ represents the semi-simple component, while $\mathcal{X}_{\mathcal{E}}$ is elliptic, $\mathcal{X}_{\mathcal{H}}$ is hyperbolic, and $\mathcal{X}_{\mathcal{N}}$ is nilpotent. Furthermore, the components $\mathcal{X}_{\mathcal{E}}$, $\mathcal{X}_{\mathcal{H}}$, and $\mathcal{X}_{\mathcal{N}}$ mutually commute. Consequently, for all $t \in \mathbb{R}$, the associated flow $\varphi_t$ is a commutative,
\begin{equation*}
    \varphi_t = \varphi_t^{\mathcal{E}} \circ \varphi_t^{\mathcal{H}} \circ \varphi_t^{\mathcal{N}},
\end{equation*}
where $\{\varphi_t^i\}_{t \in \mathbb{R}}$ is the flow of $\mathcal{X}_i$ for $i \in \{\mathcal{E}, \mathcal{H}, \mathcal{N}\}$. 

Moreover, for any given linear vector field $\mathcal{X}$ on $G$ and any surjective homomorphism $\pi: G \rightarrow H$, the family $\{\psi_t\}_{t \in \mathbb{R}}$ defined by the relation
\begin{equation*}
    \pi \circ \varphi_t = \psi_t \circ \pi, \quad t \in \mathbb{R},
\end{equation*}
is a one-parameter group of automorphisms of $H$ if and only if $\ker \pi$ is a $\varphi$-invariant subgroup. 
\end{remark}

\section{Generalities on $SE(3)$ and its Lie algebra}\label{section 3}
The dynamical analysis of linear control systems on $SE(3)$ and its homogeneous spaces relies heavily on the underlying algebraic geometry of the group and its Lie algebra $\mathfrak{se}(3)$. In this section, we review these structures by detailing the explicit Lie brackets, projections, derivations, linear and invariant vector fields, and automorphisms equips us with the necessary algebraic machinery for the rest of the paper.

The group $SE(3)$ of rigid body motions in $R^3$  can be seen as the semi-direct product $SE(3)=SO(3)\ltimes\R^3$ with  product of $g_1=(R_1, v_1), g_2=(R_2, v_2)$ given by 
$$g_1g_2=(R_1R_2, v_1+R_1v_2),$$
where $SO(3)$ stands for the group of rotations of $\mathbb{R}^3$. Its Lie algebra $\mathfrak{se}(3)$ is also the semidirect product $\mathfrak{se}(3)=\mathfrak{so}(3)\ltimes\R^3$ with bracket given 
$$[(\Omega_1, \eta_1), (\Omega_2, \eta_2)]=([\Omega_1, \Omega_2], \Omega_1\eta_2-\Omega_2\eta_1),$$
where $\mathfrak{se}(3)$ is the set of the skew-symmetric matrices of $\R^3$. 

The right-invariant vector fields of $SE(3)$ are easily calculated from the product formula and differentiation. In fact, for $Y=(\Omega, \eta)\in\mathfrak{se}(3)$ and $g=(R, v)\in SE(3)$ we have that 
\begin{equation}
    \label{rightinvariant}
Y^R(g)=(dR_g)_{(I, 0)}Y=\frac{d}{ds}\Big|_{s=0}(\mathrm{e}^{t\Omega}, s\eta)(R, v)=\frac{d}{ds}\Big|_{s=0}(\mathrm{e}^{t\Omega}R, s\eta+\mathrm{e}^{t\Omega}v)=(\Omega R, \Omega v+\eta).
\end{equation}

Let us note that, fixed a basis of $\R^3$, the Lie algebra $\mathfrak{so}(3)$ can be written as 
\begin{equation*}
\mathfrak{so}(3)=\left\{ \Omega =\left( 
\begin{array}{ccc}
0 & -\omega _{3} & \omega _{2} \\ 
\omega _{3} & 0 & -\omega _{1} \\ 
-\omega _{2} & \omega _{1} & 0%
\end{array}%
\right) :~ \omega =(\omega _{1},\omega _{2},\omega _{3})\in\mathbb{R}^3
\right\}.
\end{equation*}%
In particular, any $\Omega\in\mathfrak{so}(3)$ is determined by the vector $\omega\in\mathbb{R}^3$, as in the previous definition. Moreover, it holds that 
\begin{equation}\label{equdo}
    \Omega\eta=\omega\times\eta,
\end{equation}
where $\omega\times\eta$ stands for the cross product of $\omega$ and $\eta$ in $\mathbb{R}^3$. In particular, $\Omega\omega=0$ and the subspace $\omega^{\perp}$ is invariant by $\Omega$. Moreover, restriction of $\Omega$ to $\omega^{\perp}$ is, in some appropriated basis, given as
\begin{equation}
    \label{rotation}  \Omega|_{\omega^{\perp}}=\left(\begin{array}{cc}
    0 & -\|\omega\| \\
   \|\omega\|  & 0
\end{array}\right), \hspace{.5cm}\mbox{ with }\hspace{.5cm}\|\omega\|^2=\omega_1^2+\omega^2_2+\omega_3^2,
\end{equation}
and the orthogonal projection onto $\omega^{\perp}$ is given by $$\Pi_{\omega}:\R^3\rightarrow\omega^{\perp},\hspace{.5cm}
    \Pi_{\omega}(v)=-\frac{1}{\|\omega\|^2}\Omega^2(v).$$

From the previous, we can choose a basis $\{\Omega_1, \Omega_2, \Omega_3\}$ of $\mathfrak{so}(3)$ satisfying 
$$[\Omega_1, \Omega_2]=\Omega_3, \hspace{.5cm} [\Omega_2, \Omega_3]=\Omega_1\hspace{.5cm}\mbox{ and }\hspace{.5cm}[\Omega_1, \Omega_3]=-\Omega_2.$$
Moreover, if $\omega_i\in\mathbb{R}^3$ are such that $\Omega_i\omega_i=0$ and $\|\omega_i\|=1$, for $i=1, 2, 3$, then $\{\omega_1, \omega_2, \omega_3\}$ is an orthonormal basis of $\R^3$ such that 
$$\omega_1\times\omega_2=\omega_3, \hspace{.5cm}\omega_2\times\omega_3=\omega_1\hspace{.5cm}\mbox{ and }\hspace{.5cm}\omega_1\times\omega_3=-\omega_2.$$
Furthermore, it holds that 
\begin{equation}
    \label{negativeidentity}
    \forall\eta\in\mathbb{R}^3, \hspace{.5cm}\sum_{i=1}^3\Omega_i^2\eta=-2\eta.
\end{equation}

We now provide explicit characterizations for both derivations and automorphisms. These structures will play a central role in simplifying our linear control systems.
\begin{proposition}
\label{derivationsandautalgebra}
For the algebra $\mathfrak{se}(3)$, it holds:
\begin{itemize}
    \item[(i)] For any $\mathcal{D}\in\mathrm{Der}(\mathfrak{se}(3))$ there exist $\Omega_0\in\mathfrak{so}(3), \eta_0\in\R^3$ and $\lambda\in\mathbb{R}$ such that 
    $$\forall (\Omega, \eta)\in \mathfrak{se}(3), \hspace{.5cm}\mathcal{D}(\Omega, \eta)=([\Omega_0, \Omega], \Omega_0\eta-\Omega\eta_0+\lambda \eta) .$$

    \item[(ii)] For any $\phi\in\mathrm{Aut}(\mathfrak{se}(3))$ there exist $Q_0\in\mathrm{SO}(3), \xi_0\in\R^3$ and $\mu\in\mathbb{R}^*$ such that 
    $$\forall (\Omega, \eta)\in \mathfrak{se}(3), \hspace{.5cm}\phi(\Omega, \eta)=(Q_0\Omega Q_0^{-1}, \mu Q_0\eta-Q_0\Omega Q_0^{-1}\xi_0) .$$
\end{itemize}

\end{proposition}

\begin{proof} (i) Since $\{0\}\times \R^3$ is the radical soluble of $\mathfrak{se}(3)$, the derivation $\mathcal{D}$ can be written in matrix form as
    $$\mathcal{D}=\left(\begin{array}{cc}
        A & 0 \\
        B & C
    \end{array}\right), $$
    where $A:\mathfrak{so}(3)\rightarrow\mathfrak{s0}(3)$, $B:\mathfrak{so}(3)\rightarrow\mathbb{R}^3$ and $C:\R^3\rightarrow \R^3$ are linear maps. 
    Using the derivation property, 
    $$\mathcal{D}[(\Omega_1, \eta_1), (\Omega_2, \eta_2)]=[\mathcal{D}(\Omega_1, \eta_1), (\Omega_2, \eta_2)]+[(\Omega_1, \eta_1), \mathcal{D}(\Omega_2, \eta_2)],$$
   allows us to obtain that
$$
 \hspace{-5cm}A[\Omega_1, \Omega_2]=[A\Omega_1, \Omega_2]+[\Omega_1, A\Omega_2]$$
 and 
   $$     B([\Omega_1, \Omega_2])+C\Omega_1\eta_2-C\Omega_2\eta_1=A(\Omega_1)\eta_2-\Omega_2B(\Omega_1)-\Omega_2C\eta_1+\Omega_1B(\Omega_2)+\Omega_1C\eta_2-A(\Omega_2)\eta_1,$$
   implying that $A\in\mathrm{Der}(\mathfrak{so}(3))$. Since any derivation of $\mathfrak{so}(3)$ is inner, there exists $\Omega_0\in\mathfrak{so}(3)$ such that $A=\mathrm{ad}(\Omega_0)$. Substituting on the second equation, gives us the relation
 \begin{equation}
        \label{relationD}
        B[\Omega_1, \Omega_2]+C\Omega_1\eta_2-C\Omega_2\eta_1=[\Omega_0, \Omega_1]\eta_2-\Omega_2B\Omega_1-\Omega_2C\eta_1+\Omega_1B\Omega_2+\Omega_1C\eta_2-[\Omega_0, \Omega_2]\eta_1
   \end{equation}   
In particular, if $\Omega_1=0$ we get that
$$C\Omega_2\eta_1-\Omega_2C\eta_1=[\Omega_0, \Omega_2]\eta_1, \hspace{.5cm}\forall \eta_1\in\R^3, \Omega_2\in\mathfrak{so}(3),$$
implying that $C-\Omega_0$ commutes with all elements of $\mathfrak{so}(3)$. Hence, there exists $\lambda\in\R$ such that $C=\Omega_0+\lambda I$. Using that on relation (\ref{relationD}) gives us that
\begin{equation}
    \label{relationB}
    B[\Omega_1, \Omega_2]=\Omega_1B(\Omega_2)-\Omega_2B(\Omega_1), \hspace{.5cm}\forall \Omega_1, \Omega_2\in\mathfrak{so}(3).
\end{equation}

In order to conclude the proof, it is enough to assure the existence of $\eta_0\in\mathbb{R}^3$ such that $B(\Omega)=-\Omega\eta_0$ for all $\Omega\in \mathfrak{so}(3)$. For this purpose, let us consider the basis $\{\Omega_1, \Omega_2, \Omega_3\}$, discussed previously, and define 
$$\eta_0=\frac{1}{2}\sum_{i=1}^3\Omega_iB(\Omega_i)\in\mathbb{R}^3.$$

Since $B$ is linear, in order to conclude the proof it is enough to show that $B(\Omega_i)=\Omega_i\eta_0$, for $i=1, 2, 3$. Let us show the previous for $\Omega_1$ since the other cases are analogous. 

In this case, since 
$$\sum_{i=2}^3\left\{[\Omega_1, \Omega_i]B(\Omega_i)+\Omega_iB[\Omega_1, \Omega_i]\right\}=\Omega_3B(\Omega_2)+\Omega_2B(\Omega_3)-\Omega_2B(\Omega_3)-\Omega_3B(\Omega_2)=0,$$
we get that
$$2\Omega_1\eta_0=\sum_{i=1}^3\Omega_1\Omega_iB(\Omega_i)=\Omega_1^2B(\Omega_1)+\sum_{i=2}^3\left\{[\Omega_1, \Omega_i]+\Omega_i\Omega_1\right\}B(\Omega_i)$$
$$\stackrel{(\ref{relationB})}{=}\Omega_1^2B(\Omega_1)+\sum_{i=2}^3\left\{[\Omega_1, \Omega_i]B(\Omega_i)+\Omega_iB[\Omega_1, \Omega_i]+\Omega_i^2B(\Omega_1)\right\}=\left(\sum_{i=1}^3\Omega_i^2\right)B(\Omega_1)\stackrel{(\ref{negativeidentity})}{=}-2B(\Omega_1),$$
concluding the proof.

(ii)  As in the previous case, the fact that $\{0\}\times\R^3$ is the solvable radical of $\mathfrak{se}(3)$ and that any element in $\mathrm{Aut}(SO(3))$ is an inner automorphism, allows us to obtain that $\phi\in\mathrm{Aut}(\mathfrak{se}(3))$ can be written as
    $$\phi(\Omega, \eta)=(Q_0\Omega Q_0^{-1}, B\Omega+C\eta),$$
    for some $Q_0\in\mathrm{SO}(3)$, with $B:\mathfrak{so}(3)\rightarrow\mathbb{R}^3$ and $C:\R^3\rightarrow \R^3$ linear maps satisfying
    \begin{equation}
        \label{relationAut}
B([\Omega_1, \Omega_2])=Q_0\Omega_1Q_0^{-1}B(\Omega_2)-Q_0\Omega_2Q_0^{-1}B(\Omega_1)
\hspace{.5cm}\mbox{ and }\hspace{.5cm}
Q_0\Omega_2Q^{-1}_0C\eta_1=C\Omega_2\eta_1,
    \end{equation}
    for any $\Omega_1, \Omega_2\in\mathfrak{so}(3)$ and $\eta_1, \eta_2\in\mathbb{R}^3$. As previously, the second equation implies that $Q_0^{-1}C$ commutes with any element of $\mathfrak{so}(3)$ and hence $C=\mu Q_0$, with $\mu\in\R^*$ since $C$ is nonsingular. Multiplying the first equation by $Q_0^{-1}$, we get that $Q_0^{-1}B$ satisfies relation (\ref{relationB}), and hence, there exists $\hat{\eta}_0\in\mathbb{R}^3$ such that
    $$\forall \Omega\in\mathfrak{so}(3), \hspace{.5cm}Q_0^{-1}B(\Omega)=-\Omega\hat{\eta}_0 \hspace{.5cm} \implies\hspace{.5cm}B(\Omega)=-Q_0\Omega Q_0^{-1}\xi_0, \hspace{.5cm}\mbox{ where }\hspace{.5cm}\xi_0:=Q_0\hat{\eta}_0,$$
concluding the proof.
\end{proof}

Correspondingly, the automorphisms at the Lie group level can be explicitly characterized as follows:

\begin{proposition}
    For any automorphism $\varphi\in\mathrm{Aut}(SE(3))$, there exists $Q_0\in SO(3)$, $\xi_0\in\mathbb{R}^3$ and $\mu\in\mathbb{R} \setminus \{0\}$ such that 
    $$\forall (R, v)\in SE(3), \hspace{.5cm}\varphi(R, v)=(Q_0RQ_0^{-1}, \mu Q_0v+\xi_0-Q_0R Q_0^{-1}\xi_0).$$
\end{proposition}

\begin{proof}
Let $\psi\in\mathrm{Aut}(SE(3))$. Since $(d\psi)_{(I, 0)}\in\mathrm{Aut}(\mathfrak{se}(3))$, we have by the previous proposition that 
$$(d\psi)_{(I, 0)}(\Omega, \eta)=(Q_0\Omega Q_0^{-1}, \mu Q_0\eta-Q_0\Omega Q_0^{-1}\xi_0),$$
for some $Q_0\in SO(3)$, $\xi_0\in\mathbb{R}^3$, and $\mu\in \R^*$. Define then
    $$\varphi(R, v)=(Q_0RQ_0^{-1}, \mu Q_0v+\xi_0-Q_0R Q_0^{-1}\xi_0).$$
It is straightforward to see that
\begin{align*}
    (d\varphi)_{(I, 0)}(\Omega, \eta) &= \left.\frac{d}{ds}\right|_{s=0} \varphi(\mathrm{e}^{s\Omega}, s\eta) 
    = \left.\frac{d}{ds}\right|_{s=0} \Bigl(Q_0\mathrm{e}^{s\Omega}Q_0^{-1}, \, s\mu Q_0\eta + \xi_0 - Q_0\mathrm{e}^{s\Omega}Q_0^{-1}\xi_0\Bigr) \\[1ex]
    &= (Q_0\Omega Q_0^{-1}, \, \mu Q_0\eta - Q_0\Omega Q_0^{-1}\xi_0),
\end{align*}
showing that $(d\varphi)_{(I, 0)} = (d\psi)_{(I, 0)}$. Moreover,
\begin{align*}
    \varphi(R_1, v_1)\varphi(R_2, v_2) 
    &= \Bigl(Q_0R_1Q_0^{-1}, \, \mu Q_0v_1 + \xi_0 - Q_0R_1Q_0^{-1}\xi_0\Bigr) \Bigl(Q_0R_2Q_0^{-1}, \, \mu Q_0v_2 + \xi_0 - Q_0R_2Q_0^{-1}\xi_0\Bigr) \\[1ex]
    &= \Bigl(Q_0R_1Q_0^{-1}Q_0R_2Q_0^{-1}, \, \mu Q_0v_1 + \xi_0 - Q_0R_1Q_0^{-1}\xi_0 + Q_0R_1Q_0^{-1}\bigl(\mu Q_0v_2 + \xi_0 - Q_0R_2Q_0^{-1}\xi_0\bigr)\Bigr) \\[1ex]
    &= \Bigl(Q_0R_1R_2Q_0^{-1}, \, \mu Q_0(v_1 + R_1v_2) + \xi_0 - Q_0R_1R_2Q_0^{-1}\xi_0\Bigr) = \varphi\Bigl((R_1, v_1)(R_2, v_2)\Bigr),
\end{align*}
showing that $\varphi$ is a homomorphism. Since $SE(3)$ is connected, we conclude that $\varphi = \psi$, which concludes the proof.
\end{proof}

The next result characterizes the linear vector fields on $SE(3)$.

\begin{proposition}
\label{linearvectorform}
    For any linear vector field $\mathcal{X}$ there exists $\Omega_0\in \mathfrak{so}(3)$, $\eta_0\in\mathbb{R}^3$ and $\lambda\in\R$ such that
    $$\mathcal{X}(R, v)=\Bigl([\Omega_0, R], \Omega^{\lambda}_0 v+(I-R)\eta_0\Bigr).$$
    Its flow is given by  
    $$\varphi_t(R, v)=\Bigl(\mathrm{e}^{t\Omega_0}R\mathrm{e}^{-t\Omega_0}, \mathrm{e}^{t\Omega_0^{\lambda}}v+\int_0^t\mathrm{e}^{t\Omega_0^{\lambda}}(I-R)\mathrm{e}^{-s\Omega_0^{\lambda}}\eta_0\,ds\Bigr),
         $$
         where, for simplicity, we put  $\Omega_0^{\lambda}:=\Omega_0-\lambda I$.
\end{proposition}

\begin{proof}  
Let $\mathcal{X}$ be a linear vector field with flow $\{\varphi_t\}_{t\in\mathbb{R}}$ and associated derivation $\mathcal{D}$. By Proposition \ref{derivationsandautalgebra}, there exist $\Omega_0\in \mathfrak{so}(3)$, $\eta_0\in\R^3$ and $\lambda\in \R$ such that
$$\forall (\Omega, \eta)\in \mathfrak{se}(3), \hspace{.5cm}\mathcal{D}(\Omega, \eta)=([\Omega_0, \Omega], \Omega_0^{\lambda}\eta-\Omega\eta_0).$$
Define 
\begin{equation*}
    \psi_t(R, v) = \Bigl(\mathrm{e}^{t\Omega_0}R\mathrm{e}^{-t\Omega_0}, \, \mathrm{e}^{t\Omega_0^{\lambda}}v + \int_0^t\mathrm{e}^{t\Omega_0^{\lambda}}(I-R)\mathrm{e}^{-s\Omega_0^{\lambda}}\eta_0\,ds\Bigr),
\end{equation*}
and note that, for all $(R_1, v_1), (R_2, v_2) \in SE(3)$ and $t \in \mathbb{R}$, we have that $\psi_t(R_1, v_1) \psi_t(R_2, v_2) $ is equal to
\begin{align*}
&= \Bigl(\mathrm{e}^{t\Omega_0}R_1\mathrm{e}^{-t\Omega_0}, \, \mathrm{e}^{t\Omega_0^{\lambda}}v_1 + \int_0^t\mathrm{e}^{t\Omega_0^{\lambda}}(I-R_1)\mathrm{e}^{-s\Omega_0^{\lambda}}\eta_0\,ds\Bigr) \Bigl(\mathrm{e}^{t\Omega_0}R_2\mathrm{e}^{-t\Omega_0}, \, \mathrm{e}^{t\Omega_0^{\lambda}}v_2 + \int_0^t\mathrm{e}^{t\Omega_0^{\lambda}}(I-R_2)\mathrm{e}^{-s\Omega_0^{\lambda}}\eta_0\,ds\Bigr) \\[1ex]
    &= \Bigl(\mathrm{e}^{t\Omega_0}R_1R_2\mathrm{e}^{-t\Omega_0}, \, \mathrm{e}^{t\Omega_0^{\lambda}}(v_1+R_1v_2) + \int_0^t\mathrm{e}^{t\Omega_0^{\lambda}}(I-R_1R_2)\mathrm{e}^{-s\Omega_0^{\lambda}}\eta_0\,ds\Bigr) = \psi_t\Bigl((R_1, v_1)(R_2, v_2)\Bigr).
\end{align*}
This shows that $\psi_t \in \mathrm{Aut}(SE(3))$ for all $t \in \mathbb{R}$. Since $SE(3)$ is connected, if we can show that $(d\varphi_t)_{(I, 0)} = (d\psi_t)_{(I, 0)}$ for all $t \in \mathbb{R}$, we can conclude that $\psi_t = \varphi_t$ for all $t \in \mathbb{R}$. For $\psi_t$, we have that
\begin{align*}
    (d\psi_t)_{(I, 0)}(\Omega, \eta) &= \left.\frac{d}{d\tau}\right|_{\tau=0} \psi_t(\mathrm{e}^{\tau\Omega}, \tau\eta) = \left.\frac{d}{d\tau}\right|_{\tau=0} \Bigl(\mathrm{e}^{t\Omega_0}\mathrm{e}^{\tau\Omega}\mathrm{e}^{-t\Omega_0}, \, \tau\mathrm{e}^{t\Omega_0^{\lambda}}\eta + \int_0^t\mathrm{e}^{t\Omega_0^{\lambda}}(I-\mathrm{e}^{\tau\Omega})\mathrm{e}^{-s\Omega_0^{\lambda}}\eta_0\,ds\Bigr) \\[1ex]
    &= \Bigl(\mathrm{e}^{t\Omega_0}\Omega\mathrm{e}^{-t\Omega_0}, \, \mathrm{e}^{t\Omega_0^{\lambda}}\eta - \int_0^t\mathrm{e}^{t\Omega_0^{\lambda}}\Omega\mathrm{e}^{-s\Omega_0^{\lambda}}\eta_0\,ds\Bigr).
\end{align*}

On the other hand, since by general results,
$$\forall t\in\R, \hspace{.5cm} (d\varphi_t)_{(I, 0)}=\mathrm{e}^{t\mathcal{D}}.$$
we have that, for any $(\Omega, \eta)$, the map $t\mapsto (d\varphi_t)_{(I, 0)}(\Omega, \eta)$ is the solution of the Cauchy problem 
$$\dot{Z}(t)=\mathcal{D}Z(t), \hspace{.5cm}Z(0)=(\Omega, \eta),$$
on the vectorial space $\mathfrak{so}(3)\times\R^3$. Hence, $(d\varphi_t)_{(I, 0)}(\Omega, \eta)=(\Omega(t), \eta(t))$, where $\Omega(t)$ and $\eta(t)$ satisfy
$$\left\{\begin{array}{l}
    \dot{\Omega}(t)=[\Omega_0, \Omega(t)]  \\
    \dot{\eta}(t)=\Omega_0^{\lambda}\eta(t)-\Omega(t)\eta_0
\end{array}\right.\hspace{.5cm}\mbox{ and }\hspace{.5cm}(\Omega(0), \eta(0))=(\Omega, \eta).$$
By simple verification, one sees that 
$$\Omega(t)=\mathrm{e}^{t\Omega_0}\Omega\mathrm{e}^{-t\Omega_0},$$
and hence
$$\dot{\eta}(t)=\Omega_0^{\lambda}\eta(t)-\mathrm{e}^{t\Omega_0}\Omega\mathrm{e}^{-t\Omega_0}\eta_0\implies\frac{d}{dt}\mathrm{e}^{-t\Omega_0^{\lambda}}\eta(t)=-\Omega\mathrm{e}^{-t\Omega_0^{\lambda}}\implies \eta(t)=\mathrm{e}^{t\Omega_0^{\lambda}}\eta-\int_0^t\mathrm{e}^{t\Omega_0^{\lambda}}\Omega\mathrm{e}^{-s\Omega_0^{\lambda}}\eta_0\,ds,$$
showing that
$$(d\varphi_t)_{(I, 0)}(\Omega, \eta)=\Bigl(\mathrm{e}^{t\Omega_0}\Omega\mathrm{e}^{-t\Omega_0}, \mathrm{e}^{t\Omega_0^{\lambda}}\eta-\int_0^t\mathrm{e}^{t\Omega_0^{\lambda}}\Omega\mathrm{e}^{-s\Omega_0^{\lambda}}\eta_0\,ds\Bigr)=(d\psi_t)_{(I, 0)},$$
as desired. Therefore, 
$$\mathcal{X}(R, v)=\frac{d}{dt}_{t=0}\varphi_t(R, v)=\frac{d}{dt}_{t=0}\Bigl(\mathrm{e}^{t\Omega_0}R\mathrm{e}^{-t\Omega_0}, \mathrm{e}^{t\Omega_0^{\lambda}}v+\int_0^t\mathrm{e}^{t\Omega_0^{\lambda}}(I-R)\mathrm{e}^{-s\Omega_0^{\lambda}}\eta_0\,ds\Bigr)=\Bigl([\Omega_0, R], \Omega_0^{\lambda}\eta+(I-R)\eta_0\Bigr),$$
concluding the proof.
\end{proof}

\bigskip

The next result show that semi-simple linear vector fields admits a basis in which their associated derivation is block diagonal (that is $\eta_0=0$). This fact will simplify our analysis into looking at the possible Jordan forms of the derivation associated with a linear vector field.

\begin{lemma}
\label{decomposition}
For any semi-simple linear vector field $\mathcal{X}$, there exists a decomposition $\se=\mathfrak{h}\ltimes\R^3$ with $\mathfrak{h}\simeq\mathfrak{so}(3)$ such that 
    $$\forall (R, v)\in SE(3)=H\ltimes \R^3, \hspace{.5cm}\mathcal{X}(R, v)=\Bigl([\Omega_0, R], \Omega^{\lambda}_0 v\Bigr),$$
    where $H\simeq SO(3)$ is the connected Lie subgroup of $SE(3)$ with Lie algebra $\mathfrak{h}$.
    \end{lemma}

\begin{proof}
The linear vector field $\mathcal{X}$ is semi-simple if and only if its associated derivation $\mathcal{D}$ is semi-simple. In particular, that is equivalent to say that $\Omega_0^{\lambda} \neq 0$. Let us start by considering the case where $\lambda \neq 0$. In this case, $\det(\Omega_0^{\lambda}) = -\lambda(\lambda^2 + \|\omega_0\|^2) \neq 0$. Hence, the flows of $\mathcal{X}$ and $\hat{\mathcal{X}}$ are given, respectively, by
\begin{align*}
    \varphi_t(R, v) &= \Bigl(\mathrm{e}^{t\Omega_0}R\mathrm{e}^{-t\Omega_0}, \, \mathrm{e}^{t\Omega_0^{\lambda}}v + \mathrm{e}^{t\Omega_0^{\lambda}}(I-R)(I-\mathrm{e}^{-t\Omega_0^{\lambda}})(\Omega_0^{\lambda})^{-1}\eta_0\Bigr), \\[1ex]
    \hat{\varphi}_t(R, v) &= \Bigl(\mathrm{e}^{t\Omega_0}R\mathrm{e}^{-t\Omega_0}, \, \mathrm{e}^{t\Omega_0^{\lambda}}v\Bigr).
\end{align*}
In this case, the automorphism given by $ \psi(R, v) = \Bigl(R, \, v - (I-R)(\Omega_0^{\lambda})^{-1}\eta_0\Bigr)$ satisfies
\begin{align*}
    \varphi_t(\psi(R, v)) 
    &= \biggl(\mathrm{e}^{t\Omega_0}R\mathrm{e}^{-t\Omega_0}, \, \mathrm{e}^{t\Omega_0^{\lambda}}\bigl(v - (I-R)(\Omega_0^{\lambda})^{-1}\eta_0\bigr) + \mathrm{e}^{t\Omega_0^{\lambda}}(I-R)(I-\mathrm{e}^{-t\Omega_0^{\lambda}})(\Omega_0^{\lambda})^{-1}\eta_0\biggr) \\[1ex]
    &= \Bigl(\mathrm{e}^{t\Omega_0}R\mathrm{e}^{-t\Omega_0}, \, \mathrm{e}^{t\Omega_0^{\lambda}}v - (I-R)(\Omega_0^{\lambda})^{-1}\eta_0\Bigr)= \psi\bigl(\hat{\varphi}_t(R, v)\bigr),
\end{align*}
which establishes the assertion for $H = SO(3) \times \{0\}$ and $\mathfrak{h} = \mathfrak{so}(3) \times \{0\}$.

If $\lambda=0$, then necessarily $\Omega_0\neq 0$. Since $\mathcal{D}_{|\{0\}\times\R^3}=\Omega_0$ and $\mathcal{D}$ is elliptic, there exists a three-dimensional $\mathcal{D}$-invariant subspace $\mathfrak{h}$ that complements $\{0\}\times\R^3$. Since is a homomorphism $\pi_1:\se\rightarrow \mathfrak{so}(3)$ and $\pi(\mathfrak{h})=\mathfrak{so}(3)$, it is enough to show that $\mathfrak{h}$ is a Lie subalgebra.

By Proposition \ref{derivationsandautalgebra}, the restriction of $\mathcal{D}$ to $\mathfrak{h}$ has a pair of complex eigenvalues and hence, 
$$\exists V_0, V_1, V_2\in \mathfrak{h}; \hspace{.5cm}\mathcal{D}V_0=0, \hspace{.5cm}\mathcal{D}V_1=V_2 \hspace{.5cm}\mbox{ and }\hspace{.5cm}DV_2=-V_1,$$
with $\pi(V_i)\neq 0$ for $i=0, 1, 2$. Since, by the relations 
$$\mathcal{D}[V_1, V_2]=[\mathcal{D}V_1, V_2]+[V_2, \mathcal{D}V_2]=[V_2, V_2]-[V_1, V_1]=0,$$  
    $$\mathcal{D}[V_0, V_1]=[V_0, V_2]\hspace{.5cm}\mbox{ and }\hspace{.5cm} \mathcal{D}[V_0, V_2]=-[V_0, V_2],$$
    the subspace $\mathrm{span}\{[V_0, V_1], [V_0, V_2], [V_1, V_2]\}$ is also a $\mathcal{D}$-invariant subspace that projects onto $\mathfrak{so}(3)$, we must necessarily have that $\mathfrak{h}$ is a subalgebra of $\se$. The result follows by considering $H$ as the connected Lie group with Lie algebra $\mathfrak{h}$.
\end{proof}

\bigskip

By the previous result, up to a change of basis, we can assume that the linear vector fields of $\Sigma_{SE(3)}$ has one of the following forms:
\begin{itemize}
    \item $\mathcal{X}$ is semi-simple and $\mathcal{X}(R, v)=\Bigl([\Omega_0, R], \Omega^{\lambda}_0 v\Bigr)$ with $\Omega_0^{\lambda}\neq 0$, or
    \item $\mathcal{X}$ is nilpotent,  and $\mathcal{X}(R, v)=\Bigl(0, (I-R)\eta_0\Bigr)$, with $\eta_0\neq 0$.
\end{itemize}
Moreover, the set of fixed points $\mathrm{fix}(\varphi)$ of the flow $\{\varphi_t\}_{t \in \mathbb{R}}$ of a linear vector field $\mathcal{X}$ is given by
\begin{equation*}
    \mathrm{fix}(\varphi) = 
    \begin{cases} 
        \{\mathrm{e}^{t\Omega_0} \mid t \in \mathbb{R}\} \times \{0\}, & \text{if } \mathcal{X} \text{ has a nontrivial hyperbolic part,} \\[1ex]
        \{\mathrm{e}^{t\Omega_0} \mid t \in \mathbb{R}\} \times \mathbb{R}\cdot p_0, & \text{if } \mathcal{X} \text{ is elliptic,} \\[1ex]
        \{\mathrm{e}^{t\Omega_0} \mid t \in \mathbb{R}\} \times \mathbb{R}^3, & \text{if } \mathcal{X} \text{ is nilpotent.}
    \end{cases}
\end{equation*}

\section{Linear control systems on $SE(3)$}

In this section we analyze dynamics of linear control systems on $SE(3)$. In particular we will consider the case where the derivation is semi-simple, since this is the generic case.

For simplicity, let us introduce the following control-dependent notations:
\begin{align*}
    \Omega^{\lambda}(u) &:= \Omega^{\lambda}_0 + \sum_{i=1}^m u_i\Omega_i, & \chi_{\epsilon}(u) &:= \epsilon \eta_0 + \sum_{i=1}^m u_i\eta_i, \quad \text{for } \epsilon \in \{0, 1\}, \\
    \omega(u) &:= \omega_0 + \sum_{i=1}^m u_i\omega_i, & p(u) &:= \frac{\omega(u)}{|\omega(u)|},
\end{align*}
where $\omega_i$ defines $\Omega_i$ as in Equation \eqref{equdo}. For the case $\lambda = 0$, we simply write $\Omega(u)$ instead of $\Omega^0(u)$. With these notations, Lemma \ref{decomposition} and equation (\ref{rightinvariant} yield the following characterization of linear control systems on $SE(3)$.

\begin{proposition}
    A linear control system on $SE(3)$ takes one of the following forms:
    \begin{itemize}
        \item[(i)] If the drift is semi-simple (with $\Omega^{\lambda}_0 \neq 0$), the system is given by
        \begin{equation}\tag{$\Sigma^{\mathcal{S}}_{SE(3)}$}\label{syssemi-simple}
            \begin{cases} 
                \dot{R} = \Omega(u)R + R\Omega_0 \\[1ex]
                \dot{v} = \Omega^{\lambda}(u)v + \chi_0(u)
            \end{cases}, \quad \text{where } u \in U.
        \end{equation}
        
        \item[(ii)] If the drift is nilpotent (with $\Omega_0 = 0$ and $\eta_0 \neq 0$), the system is given by
        \begin{equation}\tag{$\Sigma^{\mathcal{N}}_{SE(3)}$}\label{sysnilpotent}
            \begin{cases} 
                \dot{R} = \Omega(u)R \\[1ex]
                \dot{v} = \Omega(u)v + \chi_1(u) - R\eta_0
            \end{cases}, \quad \text{where } u \in U.
        \end{equation}
    \end{itemize}

\end{proposition}


Our aim in the subsequent sections is to analyze the dynamics and controllability of linear control systems on $SE(3)$ with semi-simple drift. Specifically, we distinguish between drifts possessing a nontrivial hyperbolic part and strictly elliptic ones. As we shall see, the presence of a hyperbolic component confines the system to a unique bounded control set, whereas in the strictly elliptic case, global controllability is achieved by using the induced system on homogeneous space $TS^2$. Due to the fundamentally different nature of polynomial drift, which requires specialized asymptotic and topological techniques, the controllability of the nilpotent case is deferred to future work.

\subsection{Semi-simple drift with nontrivial hyperbolic part}\label{hypersec}

Let us consider a linear control system with nontrivial hyperbolic part $\Sigma_{SE(3)}^{\mathcal{H}}$, that is, a linear control system with semi-simple drift where $\lambda\neq 0$. The canonical projection 
$$\pi_2: (R, v)\in SO(3)\times\R^3\mapsto v\in  \R^3,$$
conjugates $\Sigma_{SE(3)}^{\mathcal{H}}$ to the system on given by 
  \begin{flalign*} 
  \hspace{2cm}&&
\dot{v}=\Omega^{\lambda}(u)v+\chi_0(u) , \; \; \; \; \mbox{ where }\; \; \;u\in U. &&\hspace{-1cm}\left(\Sigma^{\mathcal{H}}_{\R^3}\right) \end{flalign*}
The solutions of $\Sigma_{\R^3}^{\mathcal{H}}$ for constant controls are given by
\begin{equation}
    \label{hyper}
\phi_2(t, v, u)=\mathrm{e}^{t\Omega^{\lambda}(u)}(v-v_{\lambda}(u))+v_{\lambda}(u), \hspace{.5cm}\mbox{ with }\hspace{.5cm} v_{\lambda}(u):=-\Omega^{\lambda}(u)\chi_0(u).
\end{equation}

In what follows, we show that the dynamics of $\Sigma_{SE(3)}^{\mathcal{H}}$ are determined by the system $\Sigma_{\R^3}^{\mathcal{H}}$. We start by showing that $\Sigma_{\R^3}^{\mathcal{H}}$ admits a unique control set with nonempty interior.

\begin{lemma}
    If $\Sigma_{\R^3}^{\lambda}$ satisfies the LARC, then it admits a unique control set  $D_{\lambda}$ with nonempty interior satisfying 
    $$\lambda <0 \hspace{.5cm}(\mathrm{resp.}\;\lambda>0) \hspace{.5cm}\mbox{ and }\hspace{.5cm}D_{\lambda}=\overline{\mathcal{O}_2^+(0)} \;\hspace{.5cm}\bigl(\mathrm{resp.  }\;D_{\lambda}=\mathrm{int}\mathcal{O}_2^-(0)\bigr).$$
    Moreover, $D_{\lambda}$ is bounded. 
\end{lemma}

\begin{proof}
Let us assume that $\lambda<0$. Since, for any $u\in U$, we have that 
$$|\mathrm{e}^{t\Omega^{\lambda}(u)}v|=\mathrm{e}^{t\lambda}|\mathrm{e}^{t\Omega(u)}v|=\mathrm{e}^{t\lambda}|v|,$$
then
$$\forall v\in\R^3, \hspace{.5cm}\mathrm{e}^{t\Omega^{\lambda}_0}v\rightarrow 0, \hspace{.5cm}t\rightarrow+\infty.$$
Since, $t\mapsto\mathrm{e}^{t\Omega_0^{\lambda}}v$ is the solution of $\Sigma_{\R^3}^{\lambda}$ for the constant control $0\in U$, we conclude that $0\in\overline{\mathcal{O}^+(v)}$ for all $v\in \R^3$. In particular, the set 
$$C^+=\bigcap_{v\in\R^3}\overline{\mathcal{O}_2^+(v)}, \hspace{.5cm}\mbox{ is nonempty.}$$
On the other hand, the fact that reachable sets are positively- invariant, implies that $C$ is positively-invariant and hence
$$C^+=\overline{\mathcal{O}_2^+(v)}, \hspace{.5cm}\forall v\in C^+,$$
which direct implies that $C^+=\overline{\mathcal{O}_2^+(0)}$ is a control set which, by the LARC, has nonempty interior.
It remains to show that $D_{\lambda}$ is bounded. Using the expression for the solutions of $\Sigma_{\R^3}^{\lambda}$ given in (\ref{hyper}) implies that, for any $\tau>0$ and $u\in\mathcal{U}$, 
$$\phi_2(\tau, 0, u)=\sum_{j=1}^{n-1}\mathrm{e}^{t_n\Omega^{\lambda}(u_n)}\cdots\mathrm{e}^{t_{j+1}\Omega^{\lambda}(u_{j+1})}(I-\mathrm{e}^{t_j\Omega^{\lambda}(u_j)})v_{\lambda}(u_j)+(I-\mathrm{e}^{t_n\Omega^{\lambda}(u_n)})v_{\lambda}(u_n)$$
where $n\in\mathbb{N}$, $u_1, \ldots, u_n\in U$ and $t_0=0$, $t_1, \ldots, t_n>0$ satisfy
$$\tau=\sum_{i=0}^nt_i\hspace{.5cm}\mbox{ and } \hspace{.5cm}u(t)=u_i, \hspace{.5cm}\mbox{ for }\hspace{.5cm}t\in \left[\sum_{i=0}^{j-1}t_i, \sum_{i=0}^{j}t_i\right).$$ 
On the other hand,
$$(\mathrm{e}^{t\Omega^{\lambda}(u)}-I)v_{\lambda}(u)=\int_0^t\mathrm{e}^{s\Omega^{\lambda}(u)}\chi(u)ds$$
implies that
$$|(I-\mathrm{e}^{t\Omega^{\lambda}(u)})v_{\lambda}(u)\bigr|\leq \int_0^t\bigl|\mathrm{e}^{s\Omega^{\lambda}(u)}\chi(u)\bigr|ds=\int_0^t\mathrm{e}^{s\lambda}|\chi(u)|ds=\frac{1}{\lambda}(\mathrm{e}^{t\lambda}-1)|v|.$$
Hence, we have
\begin{align*}
    |\phi_2(\tau, 0, v)| 
    &\leq \sum_{j=1}^{n-1} \biggl| \mathrm{e}^{t_n\Omega^{\lambda}(u_n)} \cdots \mathrm{e}^{t_{j+1}\Omega^{\lambda}(u_{j+1})} (I - \mathrm{e}^{t_j\Omega^{\lambda}(u_j)}) v_{\lambda}(u_j) \biggr| + \Bigl| (I - \mathrm{e}^{t_n\Omega^{\lambda}(u_n)}) v_{\lambda}(u_n) \Bigr| \\
    &\leq \sum_{j=1}^{n-1} \mathrm{e}^{(t_n + \cdots + t_{j+1})\lambda} \frac{1}{\lambda} (\mathrm{e}^{t_j\lambda} - 1) |\chi(u_j)| + \frac{1}{\lambda} (\mathrm{e}^{t_n\lambda} - 1) |\chi(u_n)| \leq \frac{C}{\lambda}(\mathrm{e}^{\tau\lambda} - 1) \leq \frac{2C}{|\lambda|}.
\end{align*}

Since $\tau>0$ and $u\in\mathcal{U}$ were arbitrary, we get that $\mathcal{O}^+(0)$ is bounded. 

For $\lambda<0$, the previous applied to the reversed-time control system together with \cite[Lemma 3.2.22]{FW}
imply that $\mathrm{int}\mathcal{O}^-(0)$ is contained in a control set $D_{\lambda}$ satisfying $\mathrm{int}D_{\lambda}=\mathrm{int}\mathcal{O}^-(0)$. However, the previous forces $D_{\lambda}$ to be negatively  invariant and hence $D_{\lambda}$ is open, which implies the result.  
\end{proof}


\begin{remark}
    Since the control system $\Sigma_{\R^2}$ is affine, the results in \cite{ADSE} apply by considering $\R^3$ as a trivial nilpotent Lie group. In particular, the existence of the control set $D_{\lambda}$ is also assured by \cite[Proposition 4.2]{ADSE}. 
\end{remark}

Next we analyze the first component of $\Sigma_{SE(3)}^{\mathcal{H}}$.

 \begin{lemma}
 \label{SO(3)}
     If $\Sigma_{SE(3)}^{\mathcal{H}}$ satisfies the LARC, then $$\lambda<0 \hspace{.5cm}(\mbox{resp. } \lambda>0)\hspace{.5cm}\mbox{ and }\hspace{.5cm}SO(3)\times\{0\}\subset\overline{\mathcal{O}^+(I, 0)}\hspace{.5cm}(\mbox{resp. }  SO(3)\times\{0\}\subset\overline{\mathcal{O}^-(I, 0)}).$$
 \end{lemma}

 \begin{proof}
    Let us start by noticing that the intersection
    $$\left(SO(3)\times\{0\}\right)\cap \overline{\mathcal{O}^+(I, 0)},$$
    is a semigroup. In fact, if $(R_1, 0), (R_2, 0)\in\overline{\mathcal{O}^+(I, 0)}$, there exists $t_k>0$ and $u_k\in\mathcal{U}$ such that 
    $$\phi(t_k, (I, 0), u_k)\rightarrow (R_1, 0), \hspace{.5cm}k\rightarrow+\infty.$$
    On the other hand, for any $k\in\mathbb{N}$ there exists $n\in\mathbb{N}$ such that $nt_0\geq t_k$, where $t_0=\tfrac{2\pi}{|\omega_0|}$. Since,  $\mathrm{e}^{nt_0\Omega_0}=I$ for any $n\in\mathbb{N}$, we have that
    $$\varphi_{-t_k}(R_2, 0)=(\mathrm{e}^{-t_k\Omega_0}R_2\mathrm{e}^{t_k\Omega_0}, 0)=(\mathrm{e}^{nt_0-t_k)\Omega_0}R_2\mathrm{e}^{-(nt_0-t_k)\Omega_0}, 0)=\varphi_{nt_0-t_k}(R_2, 0)\subset \overline{\mathcal{O}^+(I, 0)}.$$
    In particular, there exists $t'_l>0$ and $u'_l\in\mathcal{U}$ such that 
    $$\phi(t'_l, (I, 0), u_l)\rightarrow \varphi_{-t_k}(R_2, 0), \hspace{.5cm}l\rightarrow+\infty.$$
    Therefore,  
    $$\mathcal{O}^+(I, 0)\ni\phi(t_k, \phi( t'_l, (I, 0), u_l), u_k)\rightarrow \phi(t_k, \varphi_{-t_k}(R_2, 0), u_k), \hspace{.5cm}l\rightarrow +\infty,$$
    showing that 
    $$\forall k\in\mathbb{N}, \hspace{.5cm}\phi(t_k, \varphi_{-t_k}(R_2, 0), u_k)\in\overline{\mathcal{O}^+(I, 0)}.$$
    However, 
    $$\phi(t_k, \varphi_{-t_k}(R_2, 0), u_k)=\phi(t_k, (I, 0), u_k)\varphi_{t_k}\left(\varphi_{-t_k}(R_2, 0)\right)=\phi(t_k, (I, 0), u_k)(R_2, 0),$$
    together with the fact that
    $$\phi(t_k, (I, 0), u_k)(R_2, 0)\rightarrow (R_1, 0)(R_2, 0), \hspace{.5cm}k\rightarrow+\infty,$$
    imply that $(R_1, 0)(R_2, 0)\in\overline{\mathcal{O}^+(I, 0)}$, as stated.

    Let us now assume that $\lambda<0$ since the other case is analogous. By the LARC, there exists an open set $W\subset SO(3)$ such that 
     $$W\times\{v\}\subset\mathrm{int}\mathcal{O}^+(I, 0), \hspace{.5cm}\mbox{ for some }\hspace{.5cm}v\in\mathbb{R}^3.$$
     Hence,
     $$\forall R\in W, \hspace{.5cm}\mathrm{int}\mathcal{O}^+(I, 0)\ni\varphi_{nt_0}(R, v)=(R, \mathrm{e}^{nt_0\lambda}v)\rightarrow (R, 0)\hspace{.5cm}\implies\hspace{.5cm} W\times\{0\}\subset \overline{\mathcal{O}^+(I, 0)},$$
    showing that the semigroup $(SO(3)\times\{0\})\cap\overline{\mathcal{O}^+(I, 0)},$
    has nonempty interior in $SO(3)\times\{0\}$. Since $SO(3)\times\{0\}$ is a compact Lie group, we must have that 
    $$(SO(3)\times\{0\})\cap\overline{\mathcal{O}^+(I, 0)}=SO(3)\times\{0\},$$
    concluding the result.
 \end{proof}

We can now prove the main result of this section.

\begin{theorem}
If the linear control system $\Sigma^{\mathcal{H}}_{SE(3)}$
satisfies the LARC, then 
$$C_{\lambda}:=SO(3)\times D_{\lambda},$$
is the unique control set with a nonempty interior of the system. Moreover, $C_{\lambda}$ is bounded and positively (resp. negatively) invariant if $\lambda<0$ (resp. $\lambda>0$).
\end{theorem}

\begin{proof}
    Let us assume that $\lambda<0$, since the opposite case is analogous. By the previous, $D_{\lambda}$ is compact, unique and positively invariant. In particular, 
    $$\pi^{-1}(D_{\lambda})=SO(3)\times D_{\lambda}=C_{\lambda},$$
    is also compact and positively invariant. Hence, in order to conclude the result, it is enough to show that $C_{\lambda}$ is in fact a control set. Moreover, since 
    $$\forall t\geq 0, u\in\mathcal{U}, \hspace{.5cm}\phi_{t, u}(C_{\lambda})\subset C_{\lambda},$$
    and $(I, 0)\in C_{\lambda}$
    we only have to show that $$C_{\lambda}\subset\overline{\mathcal{O}^+(I, 0)}.$$
    Furthermore, the fact that  $\mathrm{int}C_{\lambda}=SO(3)\times\mathrm{int}D_{\lambda},$ is dense in $C_{\lambda}$, implies that we only have to show that
    $$\mathrm{int}C_{\lambda}\subset \overline{\mathcal{O}^+(I, 0)}.$$
    
    We claim that 
    $$\left(SO(3)\times\{0\}\right)\cap \mathrm{int}\mathcal{O}^-(R, v), \hspace{.5cm}\forall (R, v)\in\mathrm{int}C_{\lambda}.$$
    
    In fact, let us first note that 
    $$D_{\lambda}=\overline{\mathcal{O}_2^+(0)}\hspace{.5cm}\implies\hspace{.5cm} \mathcal{O}_2^+(0)\cap\mathrm{int}D_{\lambda}\neq\emptyset.$$
    Hence, there exists $t_0>0$ and $u_0\in\mathcal{U}$ such that 
    $$\phi_2(t_0, 0, u_0):=v_0\in\mathrm{int}D_{\lambda}.$$
    On the other hand, by the LARC, $\mathrm{int}\mathcal{O}^-(R, v)\neq\emptyset$ and our initial choice of $v\in\mathrm{int}D_{\lambda}$, it holds that 
    $$\pi\left(\mathrm{int}\mathcal{O}^-(R, v)\right)\cap\mathrm{int}D_{\lambda}\neq\emptyset.$$
   Then, if $v_1\in \pi\left(\mathrm{int}\mathcal{O}^-(R, v)\right)\cap\mathrm{int}D_{\lambda}$, there exists, by exact controllability in $\mathrm{int}D_{\lambda}$, $t_1>0$ and $u_1\in\mathcal{U}$ such that
    $$v_1=\phi_2(t_1, v_0, u_1)=\phi_2(t_1, \phi_2(t_0, 0, u_0), u_1)=\phi_2(t_1+t_0, 0, u),$$
    where $u\in\mathcal{U}$ is the concantenation of $u_0$ and $u_1$. Therefore, we have
\begin{align*}
    0 &= (\phi_2)_{-(t_1+t_0), \Theta_{t_1+t_0}u}(v_1) \subset (\phi_2)_{-(t_1+t_0), \Theta_{t_1+t_0}u}\Bigl( \pi\bigl(\mathrm{int}\,\mathcal{O}^-(R, v)\bigr) \Bigr) \\[1.5ex]
      &= \pi\Bigl(\phi_{-(t_1+t_0), \Theta_{t_1+t_0}u}\bigl(\mathrm{int}\,\mathcal{O}^-(R, v) \bigr)\Bigr)\subset \pi\bigl(\mathrm{int}\,\mathcal{O}^-(R, v) \bigr),
\end{align*}
where for the equality we used that $\pi$ conjugates the systems $\Sigma_{SE(3)}^{\mathcal{H}}$ and $\Sigma_{\mathbb{R}^3}^{\mathcal{H}}$ and for the last inclusion the negatively invariance of controllable sets. Consequently, 
$$\left(SO(3)\times\{0\}\right)\cap\mathrm{int}\,\mathcal{O}^-(R, v)=\pi^{-1}(0)\cap \mathrm{int}\mathcal{O}^-(R, v)\neq\emptyset.$$

Therefore, for any $(R, v)\in\mathrm{int}C_{\lambda}$, there exists $R_0\in SO(3)$, $t>0$ and $u\in\mathcal{U}$ such that 
$$\phi(t, (R_0, 0), u)=(R, v).$$
By Lemma \ref{SO(3)}, there exists $t_k>0$, $u_k\in\mathcal{U}$ such that
$$\phi(t_k, (I, 0), u_k)\rightarrow (R_0, 0), \hspace{.5cm}k\rightarrow+\infty,$$
which by continuity gives us that
$$\mathcal{O}^+(I, 0)\ni \phi(t, \phi(t_k, (I, 0), u_k), u)\rightarrow \phi(t, (R_0, I), u)=(R, v)\hspace{.2cm}\implies\hspace{.2cm} (R, v)\in\overline{\mathcal{O}^+(I, 0)},$$
and hence $C_{\lambda}=\overline{\mathcal{O}^+(I, 0)}$, concluding the proof.
\end{proof}

\begin{remark}
    Let us note that, by the positively (resp. negatively) invariance of $C_{\lambda}$, it also holds that
    $$C_{\lambda}=\overline{\mathcal{O}^+(I, 0)} \hspace{.5cm}\mbox{ for }\hspace{.5cm}\lambda<0\hspace{.5cm}(\mbox{resp.}\; C_{\lambda}=\mathrm{int}\,\mathcal{O}^-(I, 0) \hspace{.5cm}\mbox{ for }\hspace{.5cm}\lambda>0) $$
\end{remark}



\subsection{Elliptic drift}\label{trivialhyper}

In this section we analyze linear control systems whose drift are elliptic that is
$$\mathcal{X}(R, v)=([\Omega_0, R], \Omega_0v), \hspace{.5cm}\Omega_0\neq 0.$$

We start by showing that the reachable set of a linear control system with elliptic drift is a semigroup. Such result was proved in \cite[Lemma 4.3]{VAAS} in a more general result. For completeness purposes, we presented here an alternative prove adapted for our setup. 

    \begin{proposition}
        For an elliptic linear control system $\Sigma_{SE(3)}^{\mathcal{E}}$ satisfying the LARC, it holds that $\mathrm{int}\,\mathcal{O}^+(I, 0)$ and $\mathrm{int}\mathcal{O}^-\,(I, 0)$ are semigroups.
    \end{proposition}

\begin{proof}
    By Lemma \ref{decomposition}, there is a decomposition of $SE(3)$ such that the flow of the drift $\mathcal{X}$ is written as 
    $$\varphi_t(R, v)=\left(\mathrm{e}^{t\Omega_0}R\mathrm{e}^{-t\Omega_0}, \mathrm{e}^{t\Omega_0}v\right).$$
    In particular, $\varphi_t$ is  periodic. Therefore, the positive invariance of $\mathrm{int}\mathcal{O}^+(I, 0)$ implies that 
    $$\forall t\in\R, (R, v)\in \mathrm{int}\mathcal{O}^+(I, 0), \hspace{.5cm} \varphi_t(R, v)\in\mathrm{int}\mathcal{O}^+(I, 0).$$ 
Let $(R_1, v_1), (R_2, v_2)\in\mathrm{int}\mathcal{O}^+(I, 0)$ and consider $V_2$ be a neighborhood of $(R_2, v_2)$ contained in $\mathrm{int}\mathcal{O}^+(I, 0)$. If $t_1>0$ is such that $(R_1, v_1)\in\mathcal{O}^+_{t_1}(I, 0)$, then $\varphi_{-t_1}(V_2)\subset\mathrm{int}\mathcal{O}^+(I, 0)$. In particular, for any $(R_2', v_2')\in V_2$, there exists $t_2>0$ such that $\varphi_{-t_1}(R_2', v_2')\in\mathcal{O}^+_{t_2}(I, 0)$, implying that
    $$(R_1, v_1)(R_2', v_2')=(R_1, v_1)\varphi_{t_1}\left(\varphi_{-t_1}(R_2', v_2')\right)=\in\mathcal{O}^+_{t_1}(I, 0)\varphi_{t_1}\left(\mathcal{O}^+_{t_2}(I, 0)\right)=\mathcal{O}^+_{t_1+t_2}(I, 0)\subset\mathcal{O}^+(I, 0).$$
    Therefore, 
    $$(R_1, v_1)V_2\subset\mathcal{O}^+(I, 0)\hspace{.5cm}\implies \hspace{.5cm}(R_1, v_1)(R_2, v_2)\in \mathrm{int}\mathcal{O}^+(I, 0),$$
showing that $\mathrm{int}\mathcal{O}^+(I, 0)$ is a semigroup. Analogously, we show that the set $\mathrm{int}\,\mathcal{O}^-(I, 0)$ is a semigroup, concluding the proof.
\end{proof}

The next result shows that controllability of a linear control system on $SE(3)$ with elliptic drift can be reduced to the study of the relation between the set of fixed points and the reachable set of the system, as we see in the next results.

\begin{theorem}
\label{intersectionfixed}
   If the system $\Sigma_{SE(3)}^{\mathcal{E}}$ satisfies the LARC, then it is controllable if and only if 
   $$\mathrm{fix}(\varphi)\cap\mathrm{int}\mathcal{O}^+(I, 0).$$
\end{theorem}

\begin{proof} The system $\Sigma_{SE(3)}^{\mathcal{E}}$ is controllable if and only if 
$$SE(3)=\mathrm{int}\mathcal{O}^+(I, 0)\cap \mathrm{int}\mathcal{O}^-(I, 0).$$
However, since $\mathrm{int}\mathcal{O}^{\pm}(I, 0)$ are semigroups, we only have to show that they contains the identity of the group. Moreover, 
$$SE(3)=\mathrm{int}\mathcal{O}^+(I, 0)\hspace{.5cm}\implies\hspace{.5cm}\mathrm{int}\mathcal{O}^+(I, 0)\cap\mathrm{int}\mathcal{O}^-(I, 0)\neq\emptyset$$
$$\implies \hspace{.5cm}(I, 0)\in\mathrm{int}\mathcal{O}^-(I, 0)\hspace{.5cm}\implies \hspace{.5cm}SE(3)=\mathrm{int}\mathcal{O}^-(I, 0),$$
and hence, we only have to show that $(I, 0)\in \mathrm{int}\mathcal{O}^+(I, 0)$. In order to do that, we start by noticing that 
$$\mathrm{fix}(\varphi)\cap\mathrm{int}\mathcal{O}^+(I, 0)\hspace{.5cm} \implies \hspace{.5cm}\mathrm{int}\mathcal{O}^+(I, 0)\cap \{I\}\times\R\cdot\omega_0.$$

In fact, let $(R, v)\in\mathrm{fix}(\varphi)\cap\mathrm{int}\mathcal{O}^+(I, 0)$. Since the set of elements of finite powers are dense on compact groups, we can assume that $R^n=I$ for some $n\in\mathbb{N}$. Moreover, the fact that $Rv=v$ we have that 
    $$(R, v)^n=(R^n, nv)=(I, nv) \hspace{.5cm}\implies\hspace{.5cm}\mathrm{int}\mathcal{O}^+(I, 0)\cap \{I\}\times \R\cdot \omega_0.$$

    Let us assume consider $(I, \alpha\omega_0)\in\mathrm{int}\mathcal{O}^+(I, 0)$. By the openness of $\mathrm{int}\mathcal{O}^+(I, 0)$, there exists $0\neq  v_0\in\omega_0^{\perp}$ and such that
    $$ (\alpha\omega_0, \delta v_0)\in \mathrm{int}\mathcal{O}^+(I, 0), \hspace{.5cm}\forall \delta\in[0, 1].$$
     By positive invariance, 
    $$\mathrm{int}\mathcal{O}^{+}(I, 0)\ni \varphi_t(I, \alpha\omega_0+\delta v_0)=(I, \alpha\omega_0+ \delta \mathrm{e}^{t\Omega_0}v_0), \hspace{.5cm}\forall \delta\in[0, 1]$$
    showing that
    $$\{I\}\times \alpha\omega_0+B_{|v_0|}\subset\mathrm{int}\mathcal{O}^+(I, 0), \hspace{.5cm}\mbox{ where }\hspace{.5cm}B_{|v_0|}:=\{v\in\omega_0^{\perp}; |v|\leq |v_0|\}.$$
    Therefore, 
    \begin{equation}
        \label{disk}
    \forall N\in\mathbb{N}, \hspace{.5cm}\mathrm{int}\mathcal{O}^+(I, 0)\supset \Bigl(\{I\}\times \alpha\omega_0+B_{\delta}\Bigr)^N=\{I\}\times N\alpha\omega_0+ B_{N|v_0|}.
     \end{equation}

    On the other hand, 
    $$(I, \alpha\omega_0)\in \mathrm{int}\mathcal{O}^+(I, 0)\hspace{.5cm}\implies \hspace{.5cm}V\times\{\alpha\omega_0\}\subset \mathrm{int}\mathcal{O}^+(I, 0),$$
    for some open set $I\in V\subset SO(3)$. Since any neighborhood of the identity generates in a connected Lie group generates the group (see \cite[Proposition 2.16]{SM2}) there exists $v\in \R^3$ such that $(R, v)\in\mathrm{int}\mathcal{O}^+(I, 0)$ where $R^2=I$ and $R\omega_0=-\omega_0$. Decompose  $$v=\beta\omega_0+v_1, \hspace{.5cm}v_1\in \omega_0^{\perp}.$$
    Then, if $N\in\mathbb{N}$ is such that $|v_1|\leq N|v_0|$, we have  by (\ref{disk}) that 
    $$(I, N\alpha\omega_0-v_1)\in \{I\}\times N\alpha\omega_0+B_{N|v_0|}=\Bigl(\{I\}\times \alpha\omega_0+B_{\delta}\Bigr)^N\subset\mathrm{int}\mathcal{O}^+(I, 0),$$
    and hence
    $$\mathrm{int}\mathcal{O}^+(I, 0)\ni (I, N\alpha\omega_0-v_1)(R, v)=(R, N\alpha\omega_0-v_1-v)=(R, (N\alpha+\beta)\omega_0).$$
    Finally,
    $$\mathrm{int}\mathcal{O}^+(I, 0)\ni (R, (N\alpha+\beta)\omega_0)^2=(R^2, (N\alpha+\beta)\omega_0+R(N\alpha+\beta)\omega_0)=(I, (N\alpha+\beta)\omega_0-(N\alpha+\beta)\omega_0)=(I, 0),$$
  which concludes the proof.
\end{proof}

\begin{remark}
In order to use Theorem \ref{intersectionfixed} we will divide our analysis into two cases, depending on the function $u\in U\mapsto\langle\chi_0(u), p(u)\rangle$. More precisaly, we analyze when $0\in U$ is a isolated zero of this function. Since such function is a degree two polynomial the coordinates of $u$, if $0\in U$ is not isolated, necessarily $\langle\chi_0(u), p(u)\rangle\equiv 0$, in which case we call the system degenerated. 
\end{remark}

\subsubsection{Controllability of induced linear control systems on $TS^2$.}

In this section we consider the linear control system induced on the homogeneous space $SE(3)/H$, where $H$ is a closed $\varphi$-invariant subgroup of the set of fixed points of the drift. 
Such analysis will help us to prove controllability results for systems with trivial hyperbolic part. 

Let us use the identification 
$$TS^2=\bigcup_{p\in S^2}\{p\}\times p^{\perp}.$$

\begin{proposition}
For a fixed $p_0\in S^2$ define the map
$$\pi:SE(3)\rightarrow TS^2, \hspace{.5cm} (R, v)\mapsto (Rp_0, h(Rp_0, v)),$$
where $h(p, v)=v-\langle p, v\rangle p$,
is the orthogonal projection onto $p^{\perp}$.  The map $\pi$
factors to a diffeomorphism (still denoted by $\pi$) between $SE(3)/H_{p_0}$ and $TS^2$, where $H_{p_0}$ is the closed subgroup 
\begin{equation}
    \label{subgroup}
    H_{p_0}=\{(R, v)\in SE(3); R p_0=p_0\hspace{.3cm}\mbox{ and }\hspace{.3cm} v\in\R\cdot p_0\}.
\end{equation}
\end{proposition}

\begin{proof}
The map $\pi$ is well defined and differentiable. Since $SO(3)$ acts transitively on $S^2$, for any $p\in S^2$ there exists $R\in SO(3)$ with $p=R p_0$. Therefore, for any $(p, q)\in TS^2$, we have that $\pi(R, q)=(p, q)$, showing that $\pi$ is surjective.

On the other hand, the equality $\pi(R_1, v_1) = \pi(R_2, v_2)$ holds if and only if
\begin{align*}
    & R_1p_0 = R_2p_0 \quad \text{and} \quad v_1 - \langle R_1p_0, v_1\rangle R_1p_0 = v_2 - \langle R_2p_0, v_2\rangle R_2p_0 \\
    \iff{} & R_2^{-1}R_1p_0 = p_0 \quad \text{and} \quad v_2 - v_1 = \mu R_1\omega_0, \quad \text{with } \quad \mu = \langle R_1p_0, v_2 - v_1\rangle \\
    \iff{} & (R_1, v_1)H_{p_0} = (R_2, v_2)H_{p_0},
\end{align*}
showing that $\pi$ factors to a invertible differentiable map from $SE(3)/H_{p_0}$ to $TS^2$. In order to conclude, it is enough to show that the  differential of the map $\pi$ is surjective. For any $X=(\Omega, \eta)\in \mathfrak{se}(3)$, let us consider the right-invariant flow determined by it, that is,
$$\mathrm{e}^{t(\Omega, \eta)}(R, v)=\left(\mathrm{e}^{t\Omega}R, \mathrm{e}^{t\Omega}v+\Lambda^{\Omega}_t\eta\right).$$
Then, we obtain the following equality
\begin{align*}
\pi\left(\mathrm{e}^{t(\Omega, \eta)}(R, v)\right)&=\left(\mathrm{e}^{t\Omega}R p_0, \mathrm{e}^{t\Omega}v+\Lambda^{\Omega}_t\eta-\left\langle\mathrm{e}^{t\Omega}v+\Lambda^{\Omega}_t\eta, \mathrm{e}^{t\Omega}Rp_0\right\rangle \mathrm{e}^{t\Omega}Rp_0\right)\\
&=\left(\mathrm{e}^{t\Omega}\pi_1(R, v), \mathrm{e}^{t\Omega}\pi_2(R, v)+h\left( \mathrm{e}^{t\Omega}Rp_0,  \Lambda^{\Omega}_t\eta\right)\right),    
\end{align*}
and, since $\Lambda_0^{\Omega}\eta=0$, we get that
$$(d\pi)_{(R, v)}X(R, v)=\frac{d}{dt}_{|t=0}\pi\left(\mathrm{e}^{t(\Omega, \eta)}(R, v)\right)=\left(\Omega\pi_1(R, v), \Omega\pi_2(R, v)+h(\pi_1(R, \eta), \eta)\right).$$
Therefore, $\pi$ conjugates a right-invariant vector field $X=(\Omega, \eta)$ to the vector field $\hat{X}$ given by 
\begin{equation}
    \label{invariant}
    \hat{X}(p, q)=\left(\Omega p, \Omega q+h(p,\eta)\right).
\end{equation}
In particular, if we consider the canonical basis $\{\Omega_1, \Omega_2, \Omega_3\}$ of $SO(3)$ and its associated vectors $\{\omega_1, \omega_2, \omega_3\}$ as in Section \ref{section 3}, the vector space generated by the vector fields 
$$\hat{X}_i(p, q)=(\Omega_i p, \Omega_iq)\hspace{.5cm}\mbox{ and }\hspace{.5cm}\hat{Y}_i(p, q)=(0, h(p, \omega_i)),$$
have always dimension four, which shows that $\pi$ is a submersion, and proves the result.
\end{proof}

\bigskip

Since we are in the elliptic case, by Lemma \ref{decomposition} we can assume that $\mathcal{X}=(\Omega_0, 0)$ with $\Omega_0\neq 0$. Hence, 
$$\mathrm{fix}(\varphi)=\{(R, v)\in SE(3); \;Rp_0=p_0\hspace{.3cm}\mbox{ and }\hspace{.3cm}v\in\R\cdot p_0\}=H_{p_0},$$
where $p_0\in S^2$ satisfies $\Omega_0p_0=0$. Since
$$\varphi_t(R, v)=\left(\mathrm{e}^{t\Omega_0}R\mathrm{e}^{-t\Omega_0}, \mathrm{e}^{t\Omega_0}v\right),$$
a straightforward calculation shows that
$$\pi(\varphi_t(R, v))=\left(\mathrm{e}^{t\Omega_0}R\mathrm{e}^{-t\Omega_0}p_0, h\left(\mathrm{e}^{t\Omega_0}R\mathrm{e}^{-t\Omega_0}p_0,  \mathrm{e}^{t\Omega_0}v\right)\right)=\left(\mathrm{e}^{t\Omega_0}Rp_0,\mathrm{e}^{t\Omega_0}h\left(Rp_0, v\right) \right),$$
implying that 
$$(d\pi)_{(R, v)}\mathcal{X}(R, v)=\left(\Omega_0\pi_1(R, v), \Omega_0\pi_2(R, v)\right),$$
and showing that the vector field $\hat{\mathcal{X}}$ induced on $SE(2)/\mathrm{fix}(\varphi)$ by the elliptic vector field $\mathcal{X}$ is
\begin{equation}
    \label{linearellipt}
    \hat{\mathcal{X}}(p, q)=\left(\Omega_0p, \Omega_0q\right),
\end{equation}
and we have the following:

\begin{proposition}
    A linear control system with elliptic drift $\Sigma_{SE(3)}^{\mathcal{E}}$ projects down to a control-affine system on  $SE(3)/\mathrm{fix}(\varphi)=TS^2$ of the form
\begin{flalign*} &&\left \{ \begin{array}{l} \dot{p}=\Omega(u)p  \\ 
\dot{q}=\Omega(u)q+ h(p, \chi_0(u)) \end{array}\right. \; \; \; \; \mbox{ where }\; \; \;u\in U, &&\hspace{-1cm}\left(\Sigma^{\mathcal{E}}_{TS^2}\right) \end{flalign*}
where as previously $\Omega(u):=\Omega_0+\sum_{i}u_i\Omega_i$ and $\chi_0(u)=\sum_iu_i\eta_i$. The solutions of $\Sigma^{\mathcal{E}}_{TS^2}$ for constant control are 
\begin{equation}
    \label{solutionsTS}
    \hat{\phi}_1(t, (p,q), u)=\mathrm{e}^{t\Omega(u)}p \hspace{.3cm}\mbox{ and }\hspace{.3cm}\hat{\phi}_2(t, (p, q), u)=\mathrm{e}^{t\Omega(u)}h\Bigl(p, q+t\langle \chi_0(u), p(u)\rangle p(u)+\left(\mathrm{e}^{-t\Omega(u)}-I\right)v(u)\Bigr).
\end{equation}
\end{proposition}

\begin{proof}
The expression of the induced control system in $TS^2$ are obtained from the equations of the induced invariant vector fields (\ref{invariant}) on $TS^2$, elliptic linear vector field (\ref{linearellipt}). The expressions (\ref{solutionsTS}) are easily verified by differentiation.
\end{proof}

\bigskip

In order to show the controllability of the system $\Sigma^{\mathcal{E}}_{TS^2}$, we start by showing the controllability of the system obtained by the projection onto the first component.

\begin{proposition}
\label{controlS2}
If the curve $u\in U\mapsto p(u)$ is not constant, then the control system 
\begin{flalign*} && \dot{p}=\Omega_{\epsilon}(u)p, \; \; \; \; \mbox{ with }\; \; \;u\in U, &&\hspace{-1cm}\left(\Sigma_{S^2}\right) \end{flalign*}
is controllable.
\end{proposition}

\begin{proof}
  Since the function $u\mapsto p(u)$ is not constant, its image intersect a great circle $C\subset S^2$  with $p(0)\in C$. Let us consider and arc segment $[p(u_1), p(u_2)]\subset C\cap p(U)$ with $p(0)\in (p(u_1), p(u_2))$ and such that $[p(u_1), p(u_2)]$ does not contains antipodal points. Let us not that, for any $q\in C$ and any $p\in S^2-\{\pm q\}$, the plane $p+q^{\perp}$ intersects $C$ in two points. In fact, let us define the function
  $$f:C\rightarrow\R, \hspace{.5cm}f(x)=\langle x-p, q\rangle.$$
  Then, $x\in C$ belongs to $p+q^{\perp}$ if and only if $f(x)=0$. However, 
  $$f(x)=0\hspace{.5cm}\iff \hspace{.5cm}\langle x, q\rangle=\langle p, q\rangle.$$
  Since 
$$x, q\in C\subset S^2\hspace{.5cm}\implies\hspace{.5cm}\{\langle x, q\rangle, x\in C\}=[-1, 1],$$
  the fact that $\langle p, q\rangle\in (-1, 1)$ implies the existence of distinct points $x_1, x_2\in C$ with $f(x_1)=f(x_2)=0$. We construct a periodic trajectory passing through $p$ and $p(0)$ as follows:
\begin{enumerate}
    \item[(i)] By the previous, $p+p(u_1)^{\perp}$ intersects $C$ into two points $\{p_0, p_1\}$. If $\{p_0, p_1\}\cap [p(u_1), p(u_2)]\neq\emptyset$, we go to step (iv).  If $\{p_0, p_1\}\cap [p(u_1), p(u_2)]=\emptyset$, then our initial assumption on $[p(u_1), p(u_2)]$ forces $|p_1-p(u_1)|\neq|p_0-p(u_2)|$, otherwise the triangle on the plane containing $C$ with vertices $p(u_2), p_0, p_1$ would be isosceles, and hence the vector $p(u_2)$ would be perpendicular to $p_1-p_0$. In particular, the previous would imply $p(u_2)=\pm p(u_1)$, which contradicts our initial assumptions. 
  
  Let us assume w.l.o.g. that 
    $$|p_1-p(u_1)|<|p_0-p(u_2)|.$$
    Since the point $p_1$ lies in the curve $\{\mathrm{e}^{t\Omega_{\epsilon}(u_1)}, t\in (0, t_{u_1})\}$, there exists $t_1>0$ such that $p_1=\mathrm{e}^{t_1\Omega_{\epsilon}(u_1)}p$.

    \item[(ii)]  Now, the intersection of $p_1+p(u_2)^{\perp}$ and $C$ is $\{p_1, p_2\}$. If $p_2\in [p(u_1), p(u_2)]$ we go to step (iv). If not, we must have, as previously, 
    $$|p_2-p(u_1)|<|p_1-p(u_1)|.$$
    Since the point $p_2\in \{\mathrm{e}^{t\Omega(u_2)}, t\in (0, t_{u_2})\}$, there exists $t_2>0$ such that $p_2=\mathrm{e}^{t_2\Omega_{\epsilon}(u_2)}p_1$.

    \item[(iii)]  Repeating the previous process $2n$-times we obtain points $p_{2k-1}, p_{2k}$, $k\geq 1$ in the $C$ such that
    $$\forall k\geq 1, \hspace{.5cm}|p_{2k-1}-p(u_2)|>|p_{2k}-p(u_1)|>|p_{2k+1}-p(u_2)|.$$
    Consequently, there exists $n\in\mathbb{N}$ such that $p_{2n}$ or $p_{2n-1}$ belongs to $(p(u_1), p(u_2))$. In fact, since $S^2$ is compact, we can assume w.l.o.g. that $p_{2k}\rightarrow \bar{p}$. Since the sequence $|p_{2k}-p(u_2)|$ is strictly decreasing, we must have $\bar{p}=p(u_2)$. In particular, for $k\in\mathbb{N}$ large enough, we must have $|p_{2k}-p(u_2)|<|p(u_1)-p(u_2)|$. If $p_{2k}\notin (p(u_1), p(u_2))$ then, by construction, 
    $$|p_{2k+1}-p(u_1)|<|p_{2k}-p(u_2)|<|p(u_1)-p(u_2)|\hspace{.5cm}\implies \hspace{.5cm}p_{2k+1}\in [p(u_1), p(u_2)],$$
    as stated (see Figure \ref{planar}).

    \item[(iv)]  Assume that $p_n\in[p(u_1), p(u_2)]$, for some $n\in \mathbb{N}$, and define the continuous function 
    $$g:U\rightarrow \mathbb{R}, \hspace{.5cm} g(u)=\langle p(u), p_n-p(0)\rangle.$$
    It holds that,
    $$g(0)=\langle p(0), p_n\rangle-1\hspace{.5cm}\mbox{ and }\hspace{.5cm}g(u_n)=1-\langle p_n, p(0)\rangle,$$
    where $u_n\in U$ satisfies $p_n=p(u_n)$. Since $U$ is connected and $g$ is continuous, $g(0)g(u_n)<0$ implies the existence of $u^*\in U$ such that $g(u^*)=0$. Therefore, the point $p(0)$ belongs to the intersection of $C$ with the plane $p_n+p(u^*)^{\perp}$. Since this intersection lies in $\{\mathrm{e}^{t\Omega_{\epsilon}(u^*)}p_n, t\in[0, t_{u^*}]\}$ there exists $t_*>0$ such that $\mathrm{e}^{t_*\Omega_{\epsilon}(u^*)}p_n=p(0)$.

    \item[(v)]  The previous gives us an orbit from $p$ to $p(0)$. Since such orbit is obtained by concatenation of periodic orbits, it gives us also a trajectory from $p(0)$ to $p$ by considering the complementary paths (see Figure \ref{Sphere}), which concludes the proof.
\end{enumerate}
\FloatBarrier
\begin{figure}[!ht] 
	\centering
	\begin{subfigure}{.35\textwidth}
		\centering
		\includegraphics[width=1\linewidth]{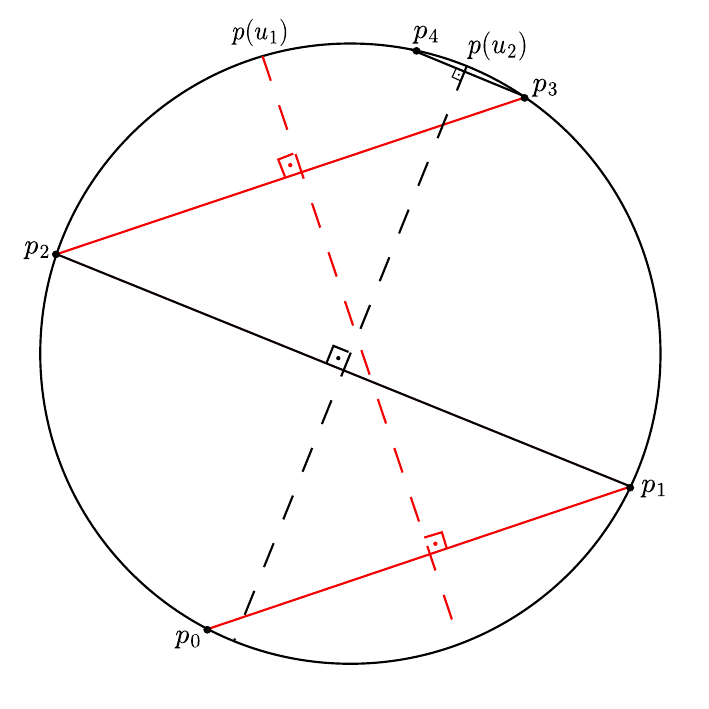}
		\caption{Trajectory on the plane containing $C$.}
		\label{planar}
	\end{subfigure}%
 \hspace{2cm}
	\begin{subfigure}{.37\textwidth}
		\centering
		\includegraphics[width=1\linewidth]{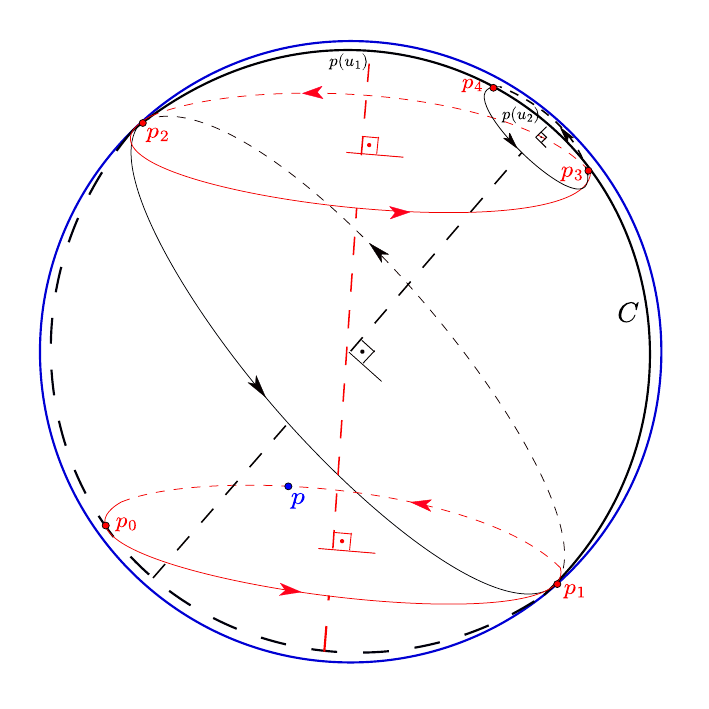}
 		\caption{Trajectory on the sphere $S^2$.}
		\label{Sphere}
	\end{subfigure}
\end{figure}
\FloatBarrier
\end{proof}

For the controllability of the whole induced system on $TS^2$, let us note that, if $t_u$ is the period of $\mathrm{e}^{t\Omega(u)}$, then for $t=kt_u$ and $k\in\mathbb{Z}$, the second component of the solution (\ref{solutionsTS}) of $\Sigma^{\mathcal{E}}_{TS^2}$ satisfies 
$$\hat{\phi}_2(kt_u, (p_0, q_0), u)=q_0+kt_u\langle \chi_0(u), p(u)\rangle h(p_0, p(u)).$$
In the same way, the second component of the solution of (\ref{solutionsTS}) starting at $(p(u), q_0)$ with constant control $u$ satisfies
$$\hat{\phi}_2(t, (p(u), q_0), u)=\mathrm{e}^{t\Omega(u)}\left(q_0-v(u)\right)+v(u).$$

\begin{theorem}
\label{inducedTS2}
If the curve $u\mapsto p(u)$ is not constant and $u\in U\mapsto \langle\chi_0(u), p(u)\rangle$ has an isolated zero at $0\in U$, then the control system $\Sigma^{\mathcal{E}}_{TS^2}$ is controllable.
\end{theorem}

\begin{proof}
    Let us define the map 
    $$f: u\in U\mapsto f(u):=\langle\chi(u), p(u)\rangle h(p(0), p(u))\in p(0)^{\perp}.$$
     Since $u\in U\mapsto p(u)\in S^2$ is not a constant curve, $0\in U$ is an isolated zero of $f$. 
    
    On the other hand, by Proposition \ref{controlS2} controllability holds on $S^2$ and hence, it is enough to construct a periodic trajectory connecting $(p(0), 0)$ with any $(p(0), q_0)$ for any $q_0\in p(0)^{\perp}$. By the previous calculation, the solution 
    $$\hat{\phi}(t, (p(0), q_0), u_0)=\left(p(0), \mathrm{e}^{t\Omega_0}q_0\right),$$
    is $\{p(0)\}\times C_0$, where $C_0$ is the circumference in $p(0)^{\perp}$ with center at the origin and radius $|q_0|$. 

    Since $0\in U$ is an isolated zero of $f$, there exists $u\in U$ such that $f(v)\neq 0$ for all $v$ in the interval $(0, u]\subset U$. By the previous calculations, for $k\in\mathbb{Z}$, it holds that 
    $$\hat{\phi}(kt_{u}, (p(0), 0), u)=(p(0), kt_{u}f(u)).$$
    Since $f(u)\neq 0$ and $t_{u}>0$, we get that  $$|kt_{u}f(u))|=|k|t_{u}|f(u)|\rightarrow+\infty, \hspace{.5cm}k\rightarrow\pm\infty.$$
    Hence, there exists $k_0\in\mathbb{Z}$ such that 
    $$|\hat{\phi}_2(\pm k_0t_{u}, (p(0), 0), u)|=|k_0t_{u}f(u))|>|q_0|,$$
    that is, the points $\phi_2(\pm k_0t_{u}, (p(0), 0), u)$ are outside $C_0$. By defining $u_s:=su$ the functions
    $$g:[0, 1]\rightarrow\R^+,\hspace{.5cm} g(s)=|k_0t_{u_s}f(u_s)|,$$
    are continuous and satisfy
    $$g(0)=0<|q_0|<|k_0t_{u}f(u))|=g(1).$$
    By the Intermediate value Theorem, there exist $s_0\in [0, 1]$ such that $g(s_0)=|q_0|$. Hence, for the control $u_0:=u_{s_0}\in U$ we have that
    $$\hat{\phi}(\pm k_0t_{u_0}, (p(0), 0), u_0))\in \{p(0)\}\times C_0.$$
    Hence, an orbit connecting $(p(0), 0)$ and $(p(0), q_0)$ is obtained as follows (Figures \ref{S^2} and \ref{tangent} illustrates the periodic trajectory constructed below):

    \begin{enumerate}
        \item[(i)]  With control $u_0$ and time $t_0:=k_0t_{u_0}>0$ the trajectory on $S^2$ rotates $k_0$-times around the point $p(0)$ on the circumference of $S^2$, given by the intersection of $S^2$ with the plane $p(0)+p(u_0)^{\perp}$. The trajectory of the second component on $p(0)^{\perp}$ goes from $0$ to the point $\hat{\phi}(k_0t_{u_0}, (p(0), 0), u_0)\in \{p(0)\}\times C_0$.

        \item[(ii)]  Since $\{p(0)\}\times C_0$ is the image of the periodic solution of the system associated with the control $u=0$, there exists a time $t_1>0$ such that the second component rotates around the origin from  $\hat{\phi}_2(k_0t_{u_0}, (p(0), 0), u_0)$ to $q_0$ and the first component stays fixed at $p(0)$.

        \item[(iii)] Using again the control $u=0$ we rotate the second component, with some time $t_2>0$, from $q_0$ to the point $\hat{\phi}(-k_0t_{u_0}, (p(0), 0), u_0)$, keeping the first component still at $p(0)$.
        
        \item[(iv)] From the point $(p(0), \hat{\phi}_2(-k_0t_{u_0}, (p(0), 0), u_0))$ with time $t_0=k_0t_{u_0}$ and control $u_0$ we go to the point 
        $(p(0), 0)$. The second component goes from $\hat{\phi}_2(-k_0t_{u_0}, (p(0), 0), u_0)$ to $0\in p(0)^{\perp}$, while the first one rotates $k_0$-times on the circumference of $S^2\cap \bigl(p(0)+p(u_0)^{\perp}\bigr)$, concluding the proof.
    \end{enumerate}

\FloatBarrier
\begin{figure}[h]
	\centering
	\begin{subfigure}{.5\textwidth}
		\centering
		\includegraphics[width=1\linewidth]{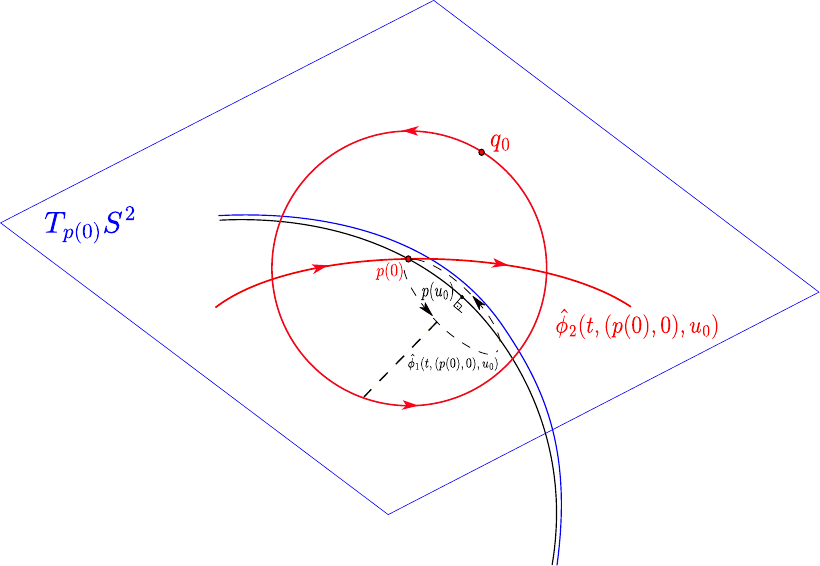}
		\caption{Trajectory on $TS^2$.}
		\label{S^2}
	\end{subfigure}%
 \hspace{0.5cm}
	\begin{subfigure}{.4\textwidth}
		\centering
		\includegraphics[width=1\linewidth]{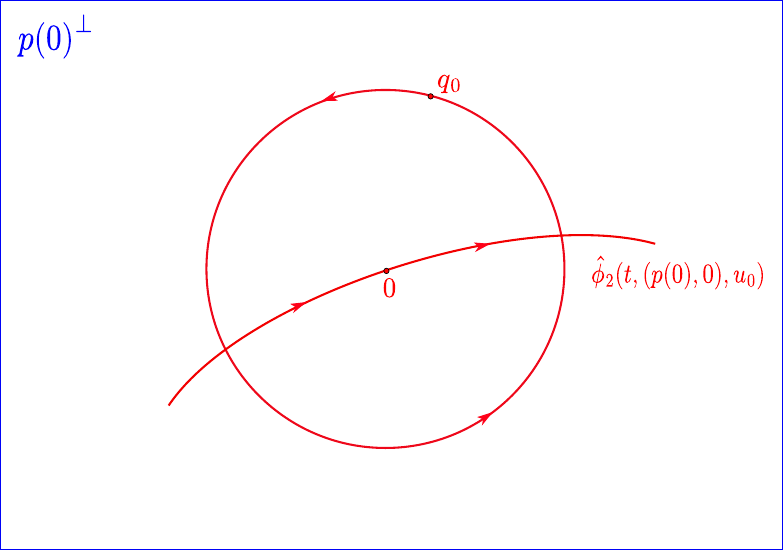}
 		\caption{Trajectory on $p(0)^{\perp}$.}
		\label{tangent}
	\end{subfigure}
\end{figure}
\FloatBarrier

\end{proof}

 \subsubsection{Controllabity of systems with elliptic drift}   

We can now prove the main result concerning linear control system with elliptic drift.

\begin{theorem}
     A linear control system with elliptic drift satisfying the LARC is controllable.
\end{theorem}

\begin{proof}
    It is very straightforward to see that, if $\Sigma_{SE(3)}^{\mathcal{E}}$ satisfies the LARC, then $\{\Omega_0, \Omega_i\}$ is linearly independent, for some $i\in\{1, \ldots, m\}$. In particular, $\omega_0$ and $\omega_i$ are not colinear, implying that $u\in U\mapsto p(u)$ is not constant. 
    
    If $0\in U$ is an isolated zero of the function $u\mapsto \langle \chi_0(u), p(u)\rangle$, the system $\Sigma_{TS^2}^{\mathcal{E}}$ induced on $TS^2=SE(3)/\mathrm{fix}(\varphi)$ by $\Sigma_{SE(3)}^{\mathcal{E}}$ is, by Theorem \ref{inducedTS2}, controllable. Let $(R, v)\in\mathrm{int}\mathcal{O}^+(I, 0)$. By the controllability on $SE(3)/\mathrm{fix}(\varphi)$, there exists $t>0$ and $u\in \mathcal{U}$ such that 
    $$\hat{\phi}(t, \pi(R, v), u)=\pi(I, 0).$$
    Since $\pi$ conjugates $\Sigma_{SE(3)}^{\mathcal{E}}$ and $\Sigma^{\mathcal{E}}_{TS^2}$ we get that 
    $$\pi(\phi(t, (R, v), u))=\hat{\phi}(t, \pi(R, v), u)=\pi(I, 0)\hspace{.5cm}\implies \hspace{.5cm}\phi(t, (R, v), u)\in\mathrm{fix}(\varphi).$$ 
    Since 
    $$\phi(t, (R, v), u)\in \phi_{t, u}\left(\mathrm{int}\mathcal{O}^+(R, v)\right)\subset \mathrm{int}\mathcal{O}^+(R, v),$$
    we conclude that 
    $$\mathrm{fix}(\varphi)\cap \mathrm{int}\mathcal{O}^+(R, v)\neq\emptyset,$$
    which by Theorem \ref{intersectionfixed} implies that $\Sigma_{SE(3)}^{\mathcal{E}}$ is controllable.

On the other hand, the system is degenerated, then $\langle\chi_0(u), p(u)\rangle=0$ for all $u\in U$, and the second component of the solutions of the system $\Sigma_{SE(3)}^{\mathcal{E}}$ are given by 
$$\phi_2(t, v, u)=\mathrm{e}^{t\Omega(u)}(v-v(u))+v(u),\hspace{.5cm}\mbox{ with }\hspace{.5cm}v(u):=\frac{1}{|\omega(u)|}\Omega(u)\chi_0(u),$$
that are circumferences with center $\langle v, p(u)\rangle p(u)+v(u)$ in the plane $\langle w-v, p(u)\rangle=0$ passing by $v$ and parallel to $p(u)^{\perp}$.  Let $(R, v)\in\mathrm{int}\mathcal{O}^+(I, 0)$, which exists by the LARC. Since elements of finite order are dense in compact groups, we can assume that $R^n=I$ and hence
    $$\mathrm{int}\mathcal{O}^+(I, 0)\ni (R, v)^n=(R^n, \underbrace{v+Rv+R^2v+\cdots+R^{n-1}v}_{\bar{v}})=(I,\bar{v})\in\{I\}\times\R^3.$$
    Decompose
    $$\bar{v}=\langle\bar{v}, p(0)\rangle p(0)+ v_0, \hspace{.5cm}v_0\in p(0)^{\perp}.$$
    If $2t=t_0$, then $\mathrm{e}^{t\Omega_0}$ restricted to $p(0)^{\perp}$ is equal to $-I_{|p(0)^{\perp}}$. Hence, 
    $$\mathrm{int}\mathcal{O}^+(I, 0)\ni \varphi_t(I, \bar{v})=(I, \langle\bar{v}, p(0)\rangle p(0)+\mathrm{e}^{t\Omega_0}v_0)=(I, \langle\bar{v}, p(0)\rangle p(0)-v_0),$$
    implying that 
    $$\mathrm{int}\mathcal{O}^+(I, 0)\ni (I, \bar{v})(I, \langle\bar{v}, p(0)\rangle p(0)-v_0)=(I, 2\langle\bar{v}, p(0)\rangle p(0))\in\mathrm{fix}(\varphi),$$
    which by Theorem \ref{intersectionfixed} implies the controllability of $\Sigma_{SE(3)}^{\mathcal{E}}$ and concludes the proof.
\end{proof}

\section{Acknowledgment}

This research was partially supported by UTA research project Fortalecimientos Grupos de Investigación Código
8802-25 and by ANID - Chile through Fondecyt Regular 1260064 (A. Da Silva)

\section{Declarations}

\par {\bf Conflict of interest} The authors declare no competing interests.

\par {\bf Data availability statement}
No data were generated or analyzed in this study.

\par {\bf AI declaration statement}
During the preparation of this work, the authors used [ChatGPT-6] for minor language editing and stylistic refinement of the text. After using this tool, the authors reviewed and edited the content as needed and take full responsibility for the content of the publication.

\end{document}